\def\arxivversion{}

\ifdefined\arxivversion
  \newcommand{\papersetup}{
\documentclass[11pt,a4paper]{article}
\usepackage[margin=1in]{geometry}
\usepackage{amsmath,amssymb,mathtools}
\usepackage{microtype}
\setlength{\emergencystretch}{1em}
\usepackage{xcolor,ifpdf,aliascnt}
\usepackage{algorithm}
\usepackage[amsmath,thmmarks,hyperref]{ntheorem}
\usepackage[colorlinks=true,linkcolor=blue!55!black,citecolor=blue!55!black,urlcolor=blue!55!black]{hyperref}
\usepackage[capitalize,nameinlink]{cleveref}

\setcounter{topnumber}{1}
\setcounter{bottomnumber}{1}
\setcounter{totalnumber}{1}

\theoremstyle{plain}
\theoremheaderfont{\normalfont\bfseries}
\theorembodyfont{\normalfont\itshape}
\theoremseparator{.}
\newtheorem{theorem}{Theorem}[section]
\newcommand{\newsiamthm}[2]{%
  \theoremstyle{plain}%
  \theoremheaderfont{\normalfont\bfseries}%
  \theorembodyfont{\normalfont\itshape}%
  \theoremsymbol{}%
  \newtheorem{#1}[theorem]{#2}%
  \AddToHook{env/#1/begin}{\crefalias{theorem}{#1}}%
}
\newcommand{\newsiamremark}[2]{%
  \theoremstyle{plain}%
  \theoremheaderfont{\normalfont\bfseries}%
  \theorembodyfont{\normalfont}%
  \theoremsymbol{}%
  \newtheorem{#1}[theorem]{#2}%
  \AddToHook{env/#1/begin}{\crefalias{theorem}{#1}}%
}
\newsiamthm{lemma}{Lemma}
\newsiamthm{proposition}{Proposition}
\newsiamthm{corollary}{Corollary}
\newsiamthm{definition}{Definition}

\theoremstyle{nonumberplain}
\theoremheaderfont{\normalfont\itshape}
\theorembodyfont{\normalfont}
\theoremsymbol{\ensuremath{\square}}
\newtheorem{proof}{Proof}
\numberwithin{theorem}{section}
\numberwithin{equation}{section}
\numberwithin{algorithm}{section}

\crefname{section}{section}{sections}
\crefname{subsection}{subsection}{subsections}
\Crefname{section}{Section}{Sections}
\Crefname{subsection}{Subsection}{Subsections}

\Crefname{figure}{Figure}{Figures}

\crefformat{equation}{\textup{#2(#1)#3}}
\crefrangeformat{equation}{\textup{#3(#1)#4--#5(#2)#6}}
\crefmultiformat{equation}{\textup{#2(#1)#3}}{ and \textup{#2(#1)#3}}
{, \textup{#2(#1)#3}}{, and \textup{#2(#1)#3}}
\crefrangemultiformat{equation}{\textup{#3(#1)#4--#5(#2)#6}}%
{ and \textup{#3(#1)#4--#5(#2)#6}}{, \textup{#3(#1)#4--#5(#2)#6}}{, and \textup{#3(#1)#4--#5(#2)#6}}

\Crefformat{equation}{#2Equation~\textup{(#1)}#3}
\Crefrangeformat{equation}{Equations~\textup{#3(#1)#4--#5(#2)#6}}
\Crefmultiformat{equation}{Equations~\textup{#2(#1)#3}}{ and \textup{#2(#1)#3}}
{, \textup{#2(#1)#3}}{, and \textup{#2(#1)#3}}
\Crefrangemultiformat{equation}{Equations~\textup{#3(#1)#4--#5(#2)#6}}%
{ and \textup{#3(#1)#4--#5(#2)#6}}{, \textup{#3(#1)#4--#5(#2)#6}}{, and \textup{#3(#1)#4--#5(#2)#6}}

\crefdefaultlabelformat{#2\textup{#1}#3}
\newcommand{\email}[1]{\href{mailto:#1}{\nolinkurl{#1}}}
\newcommand{\headers}[2]{}
\newcommand{\papersubmissionnote}{}
\newcommand{\sharedaffiliationmark}{1}

\date{}
\pagestyle{plain}
}
\else
\fi
\documentclass[11pt,a4paper]{article}
\usepackage[margin=1in]{geometry}
\usepackage{amsmath,amssymb,mathtools}
\usepackage{microtype}
\usepackage{xcolor,ifpdf,aliascnt}
\usepackage{algorithm}
\usepackage[amsmath,thmmarks,hyperref]{ntheorem}
\usepackage[colorlinks=true,linkcolor=blue!55!black,citecolor=blue!55!black,urlcolor=blue!55!black]{hyperref}
\usepackage[capitalize,nameinlink]{cleveref}

\theoremstyle{plain}
\theoremheaderfont{\normalfont\bfseries}
\theorembodyfont{\normalfont\itshape}
\theoremseparator{.}
\newtheorem{theorem}{Theorem}[section]
\newcommand{\newsiamthm}[2]{%
  \theoremstyle{plain}%
  \theoremheaderfont{\normalfont\bfseries}%
  \theorembodyfont{\normalfont\itshape}%
  \theoremsymbol{}%
  \newtheorem{#1}[theorem]{#2}%
  \AddToHook{env/#1/begin}{\crefalias{theorem}{#1}}%
}
\newcommand{\newsiamremark}[2]{%
  \theoremstyle{plain}%
  \theoremheaderfont{\normalfont\bfseries}%
  \theorembodyfont{\normalfont}%
  \theoremsymbol{}%
  \newtheorem{#1}[theorem]{#2}%
  \AddToHook{env/#1/begin}{\crefalias{theorem}{#1}}%
}
\newsiamthm{lemma}{Lemma}
\newsiamthm{proposition}{Proposition}
\newsiamthm{corollary}{Corollary}
\newsiamthm{definition}{Definition}

\theoremstyle{nonumberplain}
\theoremheaderfont{\normalfont\itshape}
\theorembodyfont{\normalfont}
\theoremsymbol{\ensuremath{\square}}
\newtheorem{proof}{Proof}
\numberwithin{theorem}{section}
\numberwithin{equation}{section}
\numberwithin{algorithm}{section}

\crefname{section}{section}{sections}
\crefname{subsection}{subsection}{subsections}
\Crefname{section}{Section}{Sections}
\Crefname{subsection}{Subsection}{Subsections}

\Crefname{figure}{Figure}{Figures}

\crefformat{equation}{\textup{#2(#1)#3}}
\crefrangeformat{equation}{\textup{#3(#1)#4--#5(#2)#6}}
\crefmultiformat{equation}{\textup{#2(#1)#3}}{ and \textup{#2(#1)#3}}
{, \textup{#2(#1)#3}}{, and \textup{#2(#1)#3}}
\crefrangemultiformat{equation}{\textup{#3(#1)#4--#5(#2)#6}}%
{ and \textup{#3(#1)#4--#5(#2)#6}}{, \textup{#3(#1)#4--#5(#2)#6}}{, and \textup{#3(#1)#4--#5(#2)#6}}

\Crefformat{equation}{#2Equation~\textup{(#1)}#3}
\Crefrangeformat{equation}{Equations~\textup{#3(#1)#4--#5(#2)#6}}
\Crefmultiformat{equation}{Equations~\textup{#2(#1)#3}}{ and \textup{#2(#1)#3}}
{, \textup{#2(#1)#3}}{, and \textup{#2(#1)#3}}
\Crefrangemultiformat{equation}{Equations~\textup{#3(#1)#4--#5(#2)#6}}%
{ and \textup{#3(#1)#4--#5(#2)#6}}{, \textup{#3(#1)#4--#5(#2)#6}}{, and \textup{#3(#1)#4--#5(#2)#6}}

\crefdefaultlabelformat{#2\textup{#1}#3}
\newcommand{\email}[1]{\href{mailto:#1}{\nolinkurl{#1}}}
\newcommand{\headers}[2]{}
\newcommand{\papersubmissionnote}{}
\newcommand{\sharedaffiliationmark}{1}

\date{}
\usepackage{amsmath,amssymb}
\usepackage{mathtools}
\usepackage{physics}
\usepackage{booktabs,tabularx,array,multirow,graphicx,needspace}
\usepackage{enumitem}
\usepackage{algorithmic}
\usepackage{xcolor}
\usepackage{tikz}
\usetikzlibrary{arrows.meta}
\usepackage{lipsum}
\usepackage{aliascnt}
\usepackage[numbers,sort]{natbib}
\usepackage{xr}
\usepackage{orcidlink}
\usepackage{cleveref}

\ifdefined\arxivversion
  \graphicspath{{figures/}}
\else
  \graphicspath{{../../image/}}
\fi

\makeatletter
\renewcommand{\theALC@unique}{\arabic{ALC@line}}
\makeatother
\crefname{line}{line}{lines}
\Crefname{line}{Line}{Lines}

\newlength{\assignmentindent}
\newcommand{\continuedassignment}[2]{%
  \settowidth{\assignmentindent}{$#1\gets$\ }%
  \parbox[t]{\linewidth}{%
    \hangindent=\assignmentindent
    \hangafter=1
    \strut\mbox{$#1\gets$\ }#2\strut\par}%
}

\definecolor{cFigOneA}{HTML}{4477AA}
\definecolor{cFigOneC}{HTML}{228833}
\definecolor{cFigOneB}{HTML}{AA3377}

\newcommand{\dist}{\operatorname{dist}}
\newcommand{\Lip}{\operatorname{Lip}}

\allowdisplaybreaks[2]

\newsiamremark{remark}{Remark}
\newsiamremark{hypothesis}{Hypothesis}
\crefname{hypothesis}{Hypothesis}{Hypotheses}
\newsiamthm{claim}{Claim}
\newsiamremark{fact}{Fact}
\crefname{fact}{Fact}{Facts}

\headers{Complexity Barriers for Constrained Optimization}{H. Hamaguchi, N. Marumo, and A. Takeda}

\newcommand{\paperfunding}{This work was supported by JSPS KAKENHI Grant Numbers JP23K28041, JP24K23853, JP26KJ0936 and JST CREST JPMJCR24Q2 and JPMJCR26Q2.}
\ifdefined\arxivversion\else
  \newcommand{\papersubmissionnote}{\thanks{Submitted to the editors December 21, 2026.
  \funding{\paperfunding}}}
  \newcommand{\sharedaffiliationmark}{2}
\fi
\title{
  The $\Omega(\varepsilon^{-2})$ Complexity Barrier for Nonconvex Constrained Optimization despite Higher-Order Smoothness
  \papersubmissionnote}

\author{%
  Hiroki Hamaguchi\,\orcidlink{0009-0005-7348-1356}%
  \thanks{Graduate School of Information Science and Technology,
    The University of Tokyo, Tokyo, Japan (\email{hirokihamaguchi0331@gmail.com}, \email{marumo@mist.i.u-tokyo.ac.jp}, \email{takeda@mist.i.u-tokyo.ac.jp}).}
  \and
  Naoki Marumo\,\orcidlink{0000-0002-7372-4275}%
  \footnotemark[\sharedaffiliationmark]
  \and
  Akiko Takeda\,\orcidlink{0000-0002-8846-4496}%
  \footnotemark[\sharedaffiliationmark]
  \thanks{Center for Advanced Intelligence Project,
    RIKEN, Tokyo, Japan.}
}

\usepackage{amsopn}

\ifpdf
\hypersetup{
  pdftitle={The Ω(ε⁻²) Complexity Barrier for Nonconvex Constrained Optimization despite Higher-Order Smoothness},
  pdfauthor={Hiroki Hamaguchi, Naoki Marumo, and Akiko Takeda}
}
\fi

\begin{document}

\maketitle

\begin{abstract}
  We study the worst-case oracle complexity of deterministic algorithms for finding an $\varepsilon$-stationary point of nonconvex composite problems with objective $f + g$, including constrained problems as a special case.
  Here, $g$ is convex and accessed through a proximal oracle.
  Proximal gradient descent requires $\mathcal{O}(\varepsilon^{-2})$ calls to the objective and proximal oracles under appropriate assumptions, but whether first-order acceleration or higher-order derivatives can improve these bounds as in the unconstrained case remains unclear.
  In this paper, we prove that both bounds are optimal for deterministic first-order algorithms.
  We construct two hard instance families: one for $\Omega(\varepsilon^{-2})$ objective oracle calls and one for $\Omega(\varepsilon^{-2})$ proximal oracle calls, even with unrestricted access to the other oracle, even in the constrained case.
  In both constructions, $f$ is quadratic, so all its derivatives of order two or higher are constant.
  For $q$th-order algorithms, the optimal proximal complexity remains $\Theta(\varepsilon^{-2})$ despite Lipschitz continuity of $\nabla f$ and $\nabla^q f$, while the optimal objective complexity is $\Theta(\varepsilon^{-(q + 1)/q})$.
  We also construct an algorithm attaining both bounds simultaneously.
\end{abstract}

\ifdefined\arxivversion\else

\fi

\section{Introduction}
\label{sec:intro}

We consider the oracle complexity for finding a first-order stationary point of the following composite optimization problem:
\begin{equation}
  \min_{x \in \mathbb{R}^n} F(x) \coloneqq f(x) + g(x),
  \label{prob:problem-composite}
\end{equation}
where $f \colon \mathbb{R}^n \to \mathbb{R}$ is a differentiable, possibly nonconvex function and $g \colon \mathbb{R}^n \to \mathbb{R} \cup \{+\infty\}$ is a proper closed convex function.
We assume an initial gap bound $F(x^{(0)}) - \inf_{x \in \mathbb{R}^n} F(x) \leq \Delta$ for a constant $\Delta > 0$.
A point $x \in \mathbb{R}^n$ satisfying
\begin{equation}
  \dist(0, \nabla f(x) + \partial g(x)) \le \varepsilon
  \label{eq:stationarity}
\end{equation}
is called an $\varepsilon$-stationary point for $\varepsilon > 0$, where $\dist(0, \mathcal{S}) \coloneqq \inf_{s \in \mathcal{S}} \norm{s}$ denotes the distance from the origin to a set $\mathcal{S} \subseteq \mathbb{R}^n$, and $\partial g(x)$ is the subdifferential of $g$ at $x$.

We study the worst-case objective and proximal oracle complexities of deterministic algorithms.
As a special case, we also consider the constrained problem: $g = \delta_{\mathcal{C}}$, where $\mathcal{C} \subseteq \mathbb{R}^n$ is a nonempty closed convex set and $\delta_{\mathcal{C}}$ is its indicator function.
When $f$ has a Lipschitz continuous gradient, Proximal Gradient Descent (ProxGD) requires $\mathcal{O}(\varepsilon^{-2})$ calls to both the objective and proximal oracles.
Projected Gradient Descent (ProjGD) has the same bounds in the constrained case, using projection oracles.
Although accelerated proximal-gradient methods and related variants have been studied~\citep{ghadimiAcceleratedGradientMethods2016,liAcceleratedProximalGradient2015,pmlr-v70-li17g,yaoEfficientInexactProximal2017,ochsIPianoInertialProximal2014}, these works do not achieve $o(\varepsilon^{-2})$ oracle complexity without additional assumptions.
Thus, we can pose the following question:

\vskip\baselineskip
\emph{Q1: Can any deterministic algorithm break the $\mathcal{O}(\varepsilon^{-2})$ proximal or projection oracle complexity barrier for composite or constrained problems?}
\vskip\baselineskip

In another relevant setting, oracle calls for $g$ have negligible cost compared with those for $f$~\citep{nesterovGradientMethodsMinimizing2013,cartisAdaptiveCubicRegularization2012,cartisSharpWorstCaseEvaluation2020}.
Whether we can at least reduce the number of oracle calls for $f$ is therefore another question of interest.
To provide background, let us review first-order complexity bounds for unconstrained optimization, i.e., $g = 0$ in \cref{prob:problem-composite}.
The standard Gradient Descent (GD) method requires $\Theta(\varepsilon^{-2})$ objective oracle calls to find an $\varepsilon$-stationary point when $f$ has a Lipschitz continuous gradient~\citep[section~10.3]{doi:10.1137/1.9781611974997}, \citep{carmonLowerBoundsFinding2020}.
Accelerated first-order methods can break this $\Theta(\varepsilon^{-2})$ barrier by exploiting higher-order smoothness of $f$~\citep{carmonAcceleratedMethodsNonConvex2018,jin2018acceleratedsaddle}.
When $\nabla^2 f$ is also Lipschitz continuous, Accelerated Gradient Descent (AGD) and related first-order methods can achieve $\mathcal{O}(\varepsilon^{-7/4})$ oracle complexity~\citep{liRestartedNonconvexAccelerated2023,marumo2024parameterfreeagd,marumoUniversalHeavyballMethod2025}.
When $\nabla^3 f$ is also Lipschitz continuous, acceleration methods including Convex Until Proven Guilty (CUPG) can achieve $\tilde{\mathcal{O}}(\varepsilon^{-5/3})$ oracle complexity~\citep{carmonConvexProvenGuilty2017,xiongParameterFreeFirstOrderAlgorithm2026}, where $\tilde{\mathcal{O}}$ suppresses logarithmic factors.
Thus, in the composite setting, one might expect first-order acceleration to also reduce the oracle calls for $f$:

\vskip\baselineskip
\emph{Q2: As with AGD for unconstrained problems, can any deterministic first-order algorithm break the $\mathcal{O}(\varepsilon^{-2})$ objective oracle complexity barrier for composite or constrained problems by exploiting higher-order smoothness of $f$?}
\vskip\baselineskip

In addition to first-order acceleration, there exist higher-order algorithms that utilize $\nabla^q f$ under the assumption of its Lipschitz continuity, for an integer $q \ge 2$.
For unconstrained problems, regularized Newton methods, cubic regularization methods, and regularized Taylor methods are known~\citep{nesterovCubicRegularizationNewton2006b,cartisAdaptiveCubicRegularisation2011,cartisAdaptiveCubicRegularisation2011a,birgin2017worstcase,royerNewtonCGAlgorithmComplexity2020}.
We write $\mathrm{AR}_{q}$ for Adaptive Regularization with $q$th-order Taylor models~\citep{birgin2017worstcase,cartisSharpWorstCaseEvaluation2020}.
These methods require $\Theta(\varepsilon^{-(q + 1)/q})$ objective oracle calls for unconstrained problems~\citep{birgin2017worstcase,carmonLowerBoundsFinding2020}, and similar bounds hold for constrained problems without accounting for the cost of handling the constraints~\citep{cartisAdaptiveCubicRegularization2012,cartisSharpWorstCaseEvaluation2020}.
Still, it remains unclear whether we can attain this $\mathcal{O}(\varepsilon^{-(q + 1)/q})$ objective oracle bound without sacrificing the $\mathcal{O}(\varepsilon^{-2})$ proximal oracle bound.
With fixed Lipschitz bounds on $\nabla f$ and $\nabla^q f$, these considerations lead to the following:

\vskip\baselineskip
\emph{Q3: Can any deterministic algorithm simultaneously attain the $\mathcal{O}(\varepsilon^{-(q + 1)/q})$ objective oracle complexity and the $\mathcal{O}(\varepsilon^{-2})$ proximal oracle complexity for composite or constrained problems?}
\vskip\baselineskip

\subsection{Our contributions}
\label{sec:contributions}

\begin{figure}[t]
  \centering
  \begin{minipage}[c]{0.55\linewidth}
    \centering
    \bfseries\boldmath
    \resizebox{\linewidth}{!}{%
    \begin{tikzpicture}[x=0.74cm,y=0.74cm,>=Stealth,font=\scriptsize,every node/.append style={scale=1.5}]
      \fill[cFigOneA!15] (0,0) rectangle (4.0,4.0);
      \fill[cFigOneA!40] (2.4,2.4) rectangle (4.0,4.0);
      \draw[cFigOneA,line width=1.7pt] (0,4.0) -- (4.0,4.0) -- (4.0,0);
      \draw[cFigOneA,line width=1.7pt,->] (4.0,0.5) -- (3.1,0.5);
      \draw[cFigOneA,line width=1.7pt,->] (0.5,4.0) -- (0.5,3.1);
      \draw[cFigOneB,line width=2.1pt] (2.4,0) -- (2.4,5.05);
      \draw[cFigOneC,line width=2.1pt] (0,2.4) -- (5.05,2.4);
      \draw[cFigOneB,line width=2.1pt,->] (2.4,4.6) -- (3.3,4.6);
      \draw[cFigOneC,line width=2.1pt,->] (4.6,2.4) -- (4.6,3.3);

      \node[below,font=\footnotesize] at (0,0) {$0$};
      \node[cFigOneB,below,align=center,font=\footnotesize] at (2.2,-0.08) {$c_g \varepsilon^{-2}$};
      \node[cFigOneA,below,font=\footnotesize] at (4.2,-0.08) {$C_g \varepsilon^{-2}$};
      \node[cFigOneC,left,xshift=1pt,font=\footnotesize] at (0,2.4) {$c_f \varepsilon^{-\frac{q + 1}{q}}$};
      \node[cFigOneA,left,xshift=1pt,font=\footnotesize] at (0,4.0) {$C_f \varepsilon^{-\frac{q + 1}{q}}$};

      \node[cFigOneB,right,scale=0.95] at (2.4,5.1) {Section~3};
      \node[cFigOneC,right,scale=0.95] at (4.6,2.85) {Section~4};
      \node[cFigOneA,right,scale=0.95] at (4.0,0.9) {Section~5};
      \node[align=center,inner xsep=0pt,scale=0.95] (matching) at (6.05,4.0) {Matching\\bounds};
      \draw[line width=1.1pt,->] (matching.west) -- (3.2,3.2);
      \fill[cFigOneA] (4.0,4.0) circle (2.5pt);
      \draw[->,line width=1.5pt,line cap=rect] (0,0) -- (5.5,0) node[right,font=\footnotesize] {$N_g$};
      \draw[->,line width=1.5pt,line cap=rect] (0,0) -- (0,5.4) node[left,font=\footnotesize] {$N_f^{(q)}$};
      \path[use as bounding box] (-1.2,-0.7) rectangle (6.0,5.7);
    \end{tikzpicture}
    }
  \end{minipage}\hspace{0.01\linewidth}%
  \begin{minipage}[c]{0.43\linewidth}
    \textbf{$f$ known (\cref{sec:projection-complexity})}\\
    $N_g \ge c_g \varepsilon^{-2}$ with no limit on $N_f^{(q)}$.\\[1.5em]
    \textbf{$\mathcal{C}$ known (\cref{sec:objective-complexity})}\\
    $N_f^{(q)} \ge c_f \varepsilon^{-\frac{q + 1}{q}}$ with no limit on $N_g$.\\[1.5em]
    \textbf{Upper bounds (\cref{sec:upper-bounds})}\\
    $N_f^{(q)} \le C_f \varepsilon^{-\frac{q + 1}{q}}$ and $N_g \le C_g \varepsilon^{-2}$.
  \end{minipage}
  \caption{
    A schematic of the componentwise worst-case oracle complexity for the problem \cref{prob:problem-composite}, for each fixed integer $q \ge 1$.
    For $q = 1$, assume fixed Lipschitz constants for $\nabla f$ and $\nabla^r f$, where $r \ge 1$ is any fixed finite integer.
    For $q \ge 2$, assume fixed Lipschitz constants for $\nabla f$ and $\nabla^q f$.
    Here, $c_f$, $c_g$, $C_f$, and $C_g$ are positive constants independent of $\varepsilon$.
    Under suitable assumptions, the optimal objective and proximal oracle complexities are $\Theta(\varepsilon^{-(q + 1)/q})$ and $\Theta(\varepsilon^{-2})$, respectively.
  }
  \label{fig:first-order-oracle-counts}
\end{figure}

In this paper, we answer all questions as follows.

\begin{itemize}[labelindent=0pt, leftmargin=*]
  \item \textbf{No to Q1 (proximal complexity, \cref{sec:projection-complexity}):} Any deterministic algorithm requires $\Omega(\varepsilon^{-2})$ oracle calls for $g$ in the worst case.
  This bound holds even in the constrained case $g = \delta_{\mathcal{C}}$ with known quadratic $f$, which means $f$ has Lipschitz continuous derivatives up to any fixed finite order.
  Here, ``known'' means that an explicit formula for $f$ is given to the algorithm, allowing unrestricted calls to objective oracles of any order.
  For $q \ge 2$, if only the Lipschitz constant of $\nabla^q f$ is fixed and no bound is imposed on that of $\nabla f$, no uniform bound on the number of oracle calls for $g$ exists, even with unrestricted oracle calls for $f$.

  \item \textbf{No to Q2 (objective complexity, \cref{sec:objective-complexity}):} The objective oracle complexity of deterministic first-order algorithms is $\Omega(\varepsilon^{-2})$ in the worst case, even when $f$ is quadratic.
  This bound holds even when $\mathcal{C}$ is a known polytope and projection oracle calls are unrestricted.
  Thus, first-order acceleration cannot break the barrier.

  \item \textbf{Yes to Q3 (simultaneous upper bounds, \cref{sec:upper-bounds}):}
  Assuming that $\nabla f$ and $\nabla^q f$ are Lipschitz continuous, we construct a higher-order algorithm that simultaneously attains the $\mathcal{O}(\varepsilon^{-(q + 1)/q})$ objective and $\mathcal{O}(\varepsilon^{-2})$ proximal oracle bounds.
  See \cref{fig:first-order-oracle-counts}.
  These results establish tightness of both lower bounds in each setting.
\end{itemize}

\subsection{Related work}
\label{sec:related}

Next, let us summarize the existing results on the oracle complexity of finding a first-order stationary point of unconstrained, constrained, and composite problems, as shown in \cref{tab:main-exponents}.

We first review unconstrained lower bounds based on the information-based complexity framework~\citep{nemirovskiiProblemComplexityMethod1983,1074100.1074475} and their proof techniques.
For first-order methods, lower bounds of $\Omega(\varepsilon^{-2})$, $\Omega(\varepsilon^{-7/4})$, and $\Omega(\varepsilon^{-5/3})$ have been established under Lipschitz continuity of the first one, two, and three derivatives, respectively~\citep{carmonLowerBoundsFinding2020,zhouSharpFirstOrderLower2026}, using so-called zero-chain functions~\citep{carmonLowerBoundsFinding2020} and their variants.
These bounds show that GD, AGD, and CUPG attain optimal rates, up to logarithmic factors for CUPG.
In contrast, we show that first-order algorithms require $\Omega(\varepsilon^{-2})$ objective oracle calls even when the first $r$ derivatives of $f$ are Lipschitz continuous for any fixed finite $r$.
Thus, constraints fundamentally obstruct these accelerations even with unrestricted oracle access to the constraints.
For higher-order methods, a lower bound of $\Omega(\varepsilon^{-(q + 1)/q})$ objective oracle calls holds for unconstrained problems with Lipschitz continuous $\nabla^q f$~\citep{carmonLowerBoundsFinding2020}.
In these lower bounds, including ours, the dimension $n$ may depend on $\varepsilon$.

\begin{table}[t]
  \centering
  \caption{Oracle complexity for the composite problem \cref{prob:problem-composite} and its unconstrained and constrained cases.
    We write $N_f^{(q)}$ and $N_g$ for the numbers of objective oracle calls of order $q$ and proximal oracle calls, respectively, as defined in \cref{sec:model}.
    The ``Lipschitz bounds'' column lists the orders of derivatives assumed to be Lipschitz continuous, where $r \ge q$ is any fixed finite integer.
    Here, a dash means that no oracle for $g$ is needed, $+\infty$ means no finite uniform bound, and n/a means the count is not considered.
    For constrained $\mathrm{AR}_{q}$, $\varepsilon$ denotes the stationarity tolerance with respect to the cited works' criticality measures, not necessarily the measure in \cref{eq:stationarity}.}
  \label{tab:main-exponents}
  \begingroup
  \small
  \setlength{\tabcolsep}{1pt}
  \renewcommand{\arraystretch}{1.2}
  \begin{tabular*}{\linewidth}{@{\extracolsep{\fill}}clcclll@{}}
    \toprule
    & & \multicolumn{2}{c}{Oracle} & \multicolumn{1}{c}{\multirow[c]{2}{*}{\vspace{-0.5em}\shortstack{Lipschitz\\bounds}}} & \multicolumn{2}{c}{Oracle counts}\\
    \cmidrule(l{\tabcolsep}r){3-4}\cmidrule(l){6-7}
    & & $\nabla^{q} f$ & $g$ & & \multicolumn{1}{c}{$N_f^{(q)}$} & \multicolumn{1}{c}{$N_g$}\\
    \midrule
    \multirow[c]{4}{*}{\rotatebox[origin=c]{90}{\scriptsize $g = 0$\,/\,$\mathcal{C} = \mathbb{R}^n$}}
    & GD~\citep{doi:10.1137/1.9781611974997,carmonLowerBoundsFinding2020}
    & $q=1$ & --- & $1$ & $\Theta(\varepsilon^{-2})$ & \multicolumn{1}{c}{---}\\
    & AGD~\citep{liRestartedNonconvexAccelerated2023,marumo2024parameterfreeagd,zhouSharpFirstOrderLower2026}
    & $q=1$ & --- & $1,2$ & $\Theta(\varepsilon^{-7/4})$ & \multicolumn{1}{c}{---}\\
    & CUPG~\citep{carmonConvexProvenGuilty2017,zhouSharpFirstOrderLower2026}
    & $q=1$ & --- & $1, r \, (\geq 3)$ & $\tilde{\Theta}(\varepsilon^{-5/3})$ & \multicolumn{1}{c}{---}\\
    & $\mathrm{AR}_{q}$~\citep{birgin2017worstcase,carmonLowerBoundsFinding2020}
    & $q \geq 1$ & --- & $q$ & $\Theta(\varepsilon^{-(q + 1)/q})$ & \multicolumn{1}{c}{---}\\
    \midrule
    \multirow[c]{5}{*}{\rotatebox[origin=c]{90}{\scriptsize General $g$ / $\mathcal{C}$}}
    & ProjGD/ProxGD~\citep{doi:10.1137/1.9781611974997,ghadimiAcceleratedGradientMethods2016}
    & $q=1$ & proj / prox & $1$
    & $\mathcal{O}(\varepsilon^{-2})$ & $\mathcal{O}(\varepsilon^{-2})$\\
    & $\mathrm{AR}_{q}$~\citep{cartisSharpWorstCaseEvaluation2020,cartisAdaptiveCubicRegularization2012}
    & $q \geq 1$ & model solve & $q$ & $\mathcal{O}(\varepsilon^{-(q + 1)/q})$ & n/a\\
    & \textbf{\Cref{thm:proximal-complexity,thm:first-order-objective,thm:first-order-upper}}
    & $q=1$ & proj / prox & $1,r \, (\geq 1)$ & $\Theta(\varepsilon^{-2})$ & $\Theta(\varepsilon^{-2})$\\
    & \textbf{\Cref{cor:unbounded-proximal}}
    & $q \geq 2$ & proj / prox & $q$ & n/a & $+\infty$\\
    & \textbf{\Cref{thm:proximal-complexity,thm:higher-order-objective,thm:higher-order-upper}}
    & $q \geq 1$ & proj / prox & $1,q$ & $\Theta(\varepsilon^{-(q + 1)/q})$ & $\Theta(\varepsilon^{-2})$\\
    \bottomrule
  \end{tabular*}
  \endgroup
\end{table}

For composite and constrained problems, other than ProjGD and ProxGD, methods based on Bregman distances~\citep{ghadimiMinibatchStochasticApproximation2016} and accelerated methods~\citep{ghadimiAcceleratedGradientMethods2016} also retain exponent $2$ in their nonconvex guarantees.
Related lower bounds hold even for linearly constrained problems under matrix-vector access models~\citep{zhuOptimalLowerUpper2023,liuLowerComplexityBounds2026}.
We complement these results by establishing lower bounds in the exact proximal/projection oracle model.
Our projection lower bound is also consistent with the one-projection guarantee of~\citep{dengConstrainedNonconvexStochastic2026}, which requires additional access to constraint values and gradients.

Existing higher-order methods reduce objective oracle calls for constrained problems under the cited criticality measures.
For convex constraints and Lipschitz continuous $\nabla^2 f$, cubic regularization achieves $\mathcal{O}(\varepsilon^{-3/2})$ evaluations under suitable subproblem conditions~\citep{cartisAdaptiveCubicRegularization2012}.
More generally, under similar assumptions and treating constraint handling as cost-free, $q$th-order models yield $\mathcal{O}(\varepsilon^{-(q + 1)/q})$ evaluations~\citep{cartisSharpWorstCaseEvaluation2020}.
Still, they do not establish whether these improved objective oracle call bounds can be attained with $\mathcal{O}(\varepsilon^{-2})$ projection calls.
The algorithm described in \cref{sec:higher-order-upper} answers this question affirmatively by attaining both bounds simultaneously.

\subsection{Organization of the paper}
\label{sec:organization}

The remainder of this paper is organized as follows.
In \cref{sec:preliminaries}, we provide preliminaries.
In \cref{sec:projection-complexity,sec:objective-complexity}, we establish the projection lower bound with known $f$ and the objective lower bound with known $\mathcal{C}$, respectively, as shown in \cref{fig:first-order-oracle-counts}.
In \cref{sec:upper-bounds}, we present algorithms and prove the corresponding first-order and higher-order upper bounds.
In \cref{sec:conclusion}, we conclude the paper and discuss future work.

\section{Preliminaries}
\label{sec:preliminaries}

Let us first introduce some notation and basic properties.
We write $x^{(0)}$ for the initial point.
For a vector $x \in \mathbb{R}^n$, both $x_i$ and $[x]_i$ denote its $i$th component.
We write $0_n$ for the zero column vector in $\mathbb{R}^n$, $0_{k \times \ell}$ for the $k \times \ell$ zero matrix, and $I_n$ for the $n \times n$ identity matrix.
For an integer $i \ge 1$, $\nabla^i f(x)$ denotes the $i$th derivative of $f$ at $x$, viewed as a symmetric $i$-linear form whenever it exists.
The notation $\norm{\cdot}$ denotes the Euclidean norm for vectors, and the induced multilinear operator norm for higher-order derivatives.
For a map $H$ from a Euclidean space to a normed space, its Lipschitz constant is $\Lip(H) \coloneqq \sup_{x \ne y} \norm{H(x) - H(y)} / \norm{x - y}$.
For $x \in \mathbb{R}^n$ and $\mathcal{S} \subseteq \mathbb{R}^n$, we extend the distance notation in \cref{sec:intro} by $\dist(x, \mathcal{S}) \coloneqq \inf_{s \in \mathcal{S}} \norm{x - s}$.
We use the convention $\dist(x, \emptyset) = +\infty$.

For a proper closed convex function $g$, let $\mathrm{dom}(g) \coloneqq \{x \in \mathbb{R}^n \mid g(x) < +\infty\}$.
Let $\partial g(x)$ and $\operatorname{prox}_{\lambda g}$ denote its subdifferential at $x$ and its proximal operator with parameter $\lambda > 0$, respectively.
The assumptions on $g$ stated in \cref{sec:intro} ensure that the proximal point exists and is unique~\citep[section~6.1]{doi:10.1137/1.9781611974997}.
For a nonempty closed convex set $\mathcal{C} \subseteq \mathbb{R}^n$, its indicator function $\delta_{\mathcal{C}}$ is defined by $\delta_{\mathcal{C}}(x) \coloneqq 0$ for $x \in \mathcal{C}$ and $\delta_{\mathcal{C}}(x) \coloneqq +\infty$ otherwise.
The proximal operator with arbitrary $\lambda > 0$ becomes the Euclidean projection $\Pi_{\mathcal{C}}(x) \coloneqq \operatorname*{argmin}_{y \in \mathcal{C}} \norm{y - x}^2$.
For $x \in \mathcal{C}$, the subdifferential of $\delta_{\mathcal{C}}$ reduces to the normal cone:
\begin{equation}
  N_{\mathcal{C}}(x) \coloneqq \partial \delta_{\mathcal{C}}(x) = \{v \in \mathbb{R}^n \mid \langle v, y - x \rangle \le 0 \text{ for all } y \in \mathcal{C}\}.
  \label{eq:normal-cone-definition}
\end{equation}
We set $N_{\mathcal{C}}(x) = \emptyset$ for $x \notin \mathcal{C}$.
Then, the stationarity condition \cref{eq:stationarity} becomes
\begin{equation}
  \dist(0, \nabla f(x) + N_{\mathcal{C}}(x)) \le \varepsilon.
  \label{eq:constrained-stationary}
\end{equation}

As an alternative stationarity measure, we can also use the gradient mapping~\citep[section~10.3]{doi:10.1137/1.9781611974997}.
With an appropriate parameter choice and a proximal-gradient step from the output, it yields the same oracle complexity exponents for classes with a Lipschitz bound on $\nabla f$~\citep[section~4, eq.~(4.1)]{drusvyatskiyEfficiencyMinimizingCompositions2019}.

\subsection{Problem classes and oracles}
\label{sec:problem-classes-oracles}

Fix an integer $r \ge 1$ and positive bounds $\Delta, L_1, L_r$.
Define $\mathcal{I}_r(\Delta; L_1, L_r)$ to be the class of all pairs $I = (f, g)$ satisfying
\begin{equation}
  \begin{aligned}
     & \begin{alignedat}{2}
       & f \colon \mathbb{R}^n \to \mathbb{R},
       &\qquad & g \colon \mathbb{R}^n \to \mathbb{R} \cup \{+\infty\} \text{ is proper closed convex}, \\
       & x^{(0)} \coloneqq 0_n \in \mathrm{dom}(g),
       &\qquad & F(x^{(0)}) - \inf_{x \in \mathbb{R}^n} F(x) \le \Delta \quad(F = f + g),
     \end{alignedat} \\
     & \norm{\nabla^i f(x) - \nabla^i f(y)} \le L_i \norm{x - y}
    \qquad\text{for all } x, y \in \mathbb{R}^n \text{ and } i \in \{1, r\}.
  \end{aligned}
  \label{eq:problem-class}
\end{equation}
Here, the dimension $n \ge 1$ may vary across instances.
For $r = 1$, we write $\mathcal{I}_1(\Delta; L_1)$.
For all $i=2,\dots,r-1$ with $r \ge 3$, interpolation inequalities~\citep{rainerInterpolationDerivativesUltradifferentiable2025} bound $\Lip(\nabla^i f)$ in terms of $r, L_1, L_r$, independently of the dimension.
For example, the class $\mathcal{I}_1(1; 1)$ has initial gap at most $1$ and $\Lip(\nabla f) \le 1$.
For the constrained problem, the initial conditions become $x^{(0)} \in \mathcal{C}$ and $f(x^{(0)}) \allowbreak - \inf_{x \in \mathcal{C}} f(x) \le \Delta$.
For $r \ge 2$, define $\hat{\mathcal{I}}_r(\Delta; L_r)$ by retaining only the derivative inequality for $i = r$ in \cref{eq:problem-class}.
In both classes, all bounds are fixed independently of the dimension and target accuracy.

For an integer $q \geq 1$, each objective query at $x$ returns $f(x), \nabla f(x), \ldots, \nabla^q f(x)$, and each proximal query with inputs $\lambda > 0$ and $x$ returns $\operatorname{prox}_{\lambda g}(x)$.
When $g = \delta_{\mathcal{C}}$, each projection query takes only a point $x$ as input and returns $\Pi_{\mathcal{C}}(x)$.

\subsection{Algorithm model and complexity}
\label{sec:model}

Fix a problem class $\mathcal{I}$ of instances $I = (f, g)$.
We use the following conventions~\citep[section~2.2]{carmonLowerBoundsFinding2020}.
\begin{itemize}[labelindent=0pt, leftmargin=*]
  \item \textbf{Determinism.}
  An algorithm $A$ is a deterministic function that maps the initial inputs and query-response history to the next query or output.
  The initial inputs include $x^{(0)}, n, \varepsilon, \Delta, L_1, L_r$ for $\mathcal{I}_r(\Delta; L_1, L_r)$.
  We omit these parameters in the notation.
  When $f$ or $\mathcal{C}$ is known, its explicit description is also given.

  \item \textbf{Query-response history.}
  We record only calls to unknown oracles.
  When $g = \delta_{\mathcal{C}}$ and either $f$ or $\mathcal{C}$ is known, the history after $k$ such calls is $\{(x^{(j)}, y^{(j)})\}_{j = 1}^{k}$, where $y^{(j)}$ is the response at $x^{(j)}$.
  In general, we also record which oracle was queried and, for proximal calls, the parameter $\lambda > 0$.

  \item \textbf{Queries and output.}
  Given the initial inputs and a consistent history, $A$ makes the next query $x$ to an unknown oracle or returns an output $\hat{x}$.\footnote{Each query accesses only one oracle, whereas verifying stationarity of an output involves information about both. We therefore distinguish the output from the query points.}
  A history is consistent if some $I \in \mathcal{I}$ with the given initial inputs yields all recorded responses.
  If the history is inconsistent, $A$ need not return a value.

  \item \textbf{Algorithm classes.}
  Let $\mathcal{A}^{(q)}(\mathcal{I}, \varepsilon)$ denote the class of deterministic $q$th-order algorithms that return an $\varepsilon$-stationary output after finitely many oracle queries on every $I \in \mathcal{I}$.
  We write $\mathcal{A}_f(\mathcal{I}, \varepsilon)$ for the corresponding class of deterministic algorithms when $f$ is known.
  We also write $\mathcal{A}_{\mathcal{C}}^{(1)}(\mathcal{I}, \varepsilon)$ for the corresponding class of first-order algorithms when $g = \delta_{\mathcal{C}}$ and $\mathcal{C}$ is known.

  \item \textbf{Oracle counts.}
  For $A$ and $I \in \mathcal{I}$, let $N_f^{(q)}(A, I)$ and $N_g(A, I)$ count the objective and proximal oracle calls, respectively, before $A$ outputs $\hat{x}$ satisfying \cref{eq:stationarity}.
  When $g = \delta_{\mathcal{C}}$, $N_g$ counts projection calls.
\end{itemize}

\section{Projection oracle complexity}
\label{sec:projection-complexity}

In this section, we prove an $\Omega(\varepsilon^{-2})$ projection lower bound for arbitrary deterministic algorithms, even when $f$ is known.

\subsection{Proof outline}
\label{sec:fixed-coordinates}

\begin{figure}[tbp]
  \centering
  \includegraphics[width=\linewidth]{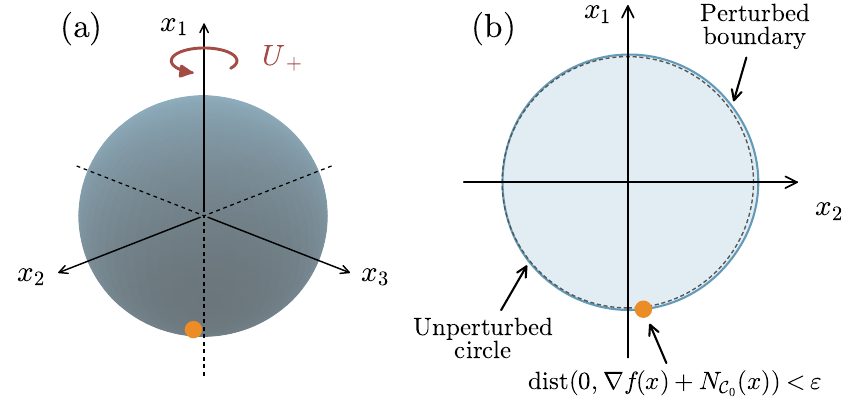}
  \caption{\textup{(a)} A three-dimensional illustration of $\mathcal{C}_0$ using parameters chosen for visibility, with an $\varepsilon$-stationary point marked in orange.
    The resisting oracle uses a rotation $U_+$.
    \textup{(b)} A cross-section through the marked point at fixed $x_3$, showing the perturbed boundary and the unperturbed circle.}
  \label{fig:projection_set_3d}
\end{figure}

We first outline the proof.
Fix an odd integer $n \ge 5$ and $\varepsilon>0$ in a range specified later.
Define the known objective $f \colon \mathbb{R}^n \to \mathbb{R}$ by
\begin{equation}
  f(x) \coloneqq x_1 - \frac{1}{2} \sum_{i = 2}^n x_i^2.
  \label{eq:known-objective}
\end{equation}
The algorithm is given this formula and the initial point $x^{(0)} = 0_n$.
This $f$ decreases with smaller values of $x_1$ or greater distance from the $x_1$-axis.
We adversarially construct the feasible set $\mathcal{C}$ by rotating the original feasible set $\mathcal{C}_0 \subseteq \mathbb{R}^n$, which is closed convex and contains $0_n$, as illustrated in \cref{fig:projection_set_3d}.
For any orthogonal matrix $U \in \mathbb{R}^{(n - 1) \times (n - 1)}$, we define the rotated feasible set:
\begin{equation}
  U_+ \coloneqq
  \begin{bmatrix}
    1 & 0_{1 \times (n - 1)} \\
    0_{(n - 1) \times 1} & U
  \end{bmatrix},
  \qquad
  U_+ \mathcal{C}_0 \coloneqq \{U_+ x \mid x \in \mathcal{C}_0\}.
  \label{eq:rotated-projection-body}
\end{equation}
Since the rotation fixes the first coordinate, $f(U_+ x) = f(x)$ for all $x \in \mathbb{R}^n$.
Let $\mathcal{I}_{\mathrm{rot}} \coloneqq \{(f, \delta_{U_+ \mathcal{C}_0}) \mid U \text{ is orthogonal}\}$ be the problem class obtained by this rotation.

To prove the lower bound, we construct a resisting oracle~\citep{nemirovskiiProblemComplexityMethod1983,nemirovskiEfficientMethodsConvex1994} that forces any deterministic algorithm $A$ solving every instance in $\mathcal{I}_{\mathrm{rot}}$ to make $\Omega(n)$ projection calls in the worst case.
The resisting oracle is outlined below and formalized in \cref{sec:projection-key-lemmas}.
\begin{enumerate}[labelindent=0pt, leftmargin=*]
  \item Initialize $U^{(0)}$ with an arbitrary orthogonal matrix.
  \item For a projection query $x^{(k)}$, rotate the feasible set with updated $U^{(k)}$ to prevent an $\varepsilon$-stationary output, then use $\Pi_{U_+^{(k)} \mathcal{C}_0}(x^{(k)})$ as the response.
  \item The remaining rotational freedom permits this construction for $k = 1, \ldots, \frac{n - 1}{2}$.
  \item The construction ensures that $(f, \delta_{U_+^{((n - 1)/2)} \mathcal{C}_0}) \in \mathcal{I}_{\mathrm{rot}}$ reproduces all responses returned so far and will serve as a hard instance for $A$.
\end{enumerate}

The mechanism for preventing the algorithm from finding an $\varepsilon$-stationary point essentially inherits the same structure as the zero-chain argument \citep[section~3]{carmonLowerBoundsFinding2020}.
For all $m = 1, \ldots, n$, define
\begin{equation}
  E_m \coloneqq \{x \in \mathbb{R}^n \mid x_i = 0 \text{ for all } i=m+1, \dots, n\}.
  \label{eq:coordinate-subspace}
\end{equation}
We assume that $\mathcal{C}_0$ constructed in \cref{sec:projection-construction} satisfies the following two conditions, as verified in \cref{sec:stationarity-obstruction}: For all $m = 1, \ldots, n - 1$ and $x \in \mathbb{R}^n$,
\begin{gather}
  \Pi_{\mathcal{C}_0}(E_m)
  \subseteq E_{m + 1}
  \label{eq:projection-support-assumption} \\
  x_n = 0 \implies \dist(0, \nabla f(x) + N_{\mathcal{C}_0}(x)) > \varepsilon.
  \label{eq:projection-residual-assumption}
\end{gather}
As shown later, if the algorithm outputs $\hat{x}$ after fewer than $\frac{n - 1}{2}$ projection calls, we can choose $U$ without changing previous responses so that $U_+^\top \hat{x} \in E_{n - 1}$, or equivalently, $[U_+^\top \hat{x}]_n = 0$.
Thus, $U_+^\top \hat{x}$ satisfies the condition in \cref{eq:projection-residual-assumption} and cannot be $\varepsilon$-stationary for the original problem, indicating that $\hat{x}$ cannot be $\varepsilon$-stationary for the rotated problem either.
Thus, for any algorithm to succeed on every instance in $\mathcal{I}_{\mathrm{rot}}$, it must make $\Omega(n)$ projection calls in the worst case.
Finally, we extend this lower bound to the general setting to obtain the $\Omega(\varepsilon^{-2})$ projection lower bound in \cref{sec:projection-main}.

\subsection{Resisting oracle and the lower bound}
\label{sec:projection-key-lemmas}

\begin{algorithm}[tbp]
  \caption{Hard-instance construction via a projection resisting oracle}
  \label{alg:resisting-oracle}
  \setlength{\abovedisplayskip}{2pt}
  \setlength{\belowdisplayskip}{2pt}
  \setlength{\abovedisplayshortskip}{2pt}
  \setlength{\belowdisplayshortskip}{2pt}
  \begin{algorithmic}[1]
    \STATE \label[line]{line:init-U} $U^{(0)} \gets$ an arbitrary orthogonal matrix in $\mathbb{R}^{(n - 1) \times (n - 1)}$.
    \FOR{$k = 1, \ldots, \frac{n - 1}{2}$}
      \STATE \label[line]{line:projection-next-query} $x^{(k)} \gets$ the query point of $A$ given the history $\{(x^{(j)}, y^{(j)})\}_{j = 1}^{k - 1}$.
      \STATE \label[line]{line:projection-query-column}\label[line]{line:projection-response-column} \continuedassignment{(u_{2 k - 1}, u_{2 k})}{an orthonormal pair orthogonal to $u_1, \ldots, u_{2 k - 2}$ such that $x_{2:n}^{(k)} \coloneqq (x_2^{(k)}, \ldots, x_n^{(k)})^\top \in \operatorname{span}\{u_1, \ldots, u_{2 k - 1}\}$.}
      \STATE \label[line]{line:projection-response} \continuedassignment{y^{(k)}}{$\Pi_{U_+^{(k)} \mathcal{C}_0}(x^{(k)})$, where $U^{(k)} = \begin{bmatrix}
          u_1 & \cdots & u_{2 k} & * & \cdots & *
        \end{bmatrix} \in \mathbb{R}^{(n - 1) \times (n - 1)}$ is an orthogonal matrix of this form.}
    \ENDFOR
    \RETURN \label[line]{line:final-instance}  $\bar{I} \coloneqq (f, \delta_{U_+^{((n - 1)/2)} \mathcal{C}_0})$.
  \end{algorithmic}
\end{algorithm}

We formally construct the resisting oracle described in \cref{sec:fixed-coordinates}.
The pseudocode is given in \cref{alg:resisting-oracle}, showing how the algorithm $A$ and the resisting oracle interact by exchanging queries $x^{(k)}$ and responses $y^{(k)}$ alternately, and how the final instance $\bar{I}$ is constructed.
See also \cref{sec:model} for the algorithm definition.

Let us explain the construction in \cref{alg:resisting-oracle}.
Since $n$ is odd, $\frac{n - 1}{2}$ is an integer.
As we establish later, $A$ must make a projection query $x^{(k)}$ in \cref{line:projection-next-query}, rather than return an output $\hat{x}$.
For this $x^{(k)}$, the resisting oracle fixes two new columns $u_{2 k - 1}, u_{2 k} \in \mathbb{R}^{n-1}$ of the orthogonal matrix $U^{(k)}$ as in \cref{line:projection-query-column}.
Specifically,
\begin{equation}
  x_{2:n}^{(k)} \coloneqq (x_2^{(k)}, \ldots, x_n^{(k)})^\top
  \in \operatorname{span}\{u_1, \ldots, u_{2 k - 1}\}.
  \label{eq:projection-point-span}
\end{equation}
To justify these choices, decompose $x_{2:n}^{(k)}$ into its component in $\operatorname{span}\{u_1, \ldots, u_{2 k - 2}\}$ and its orthogonal component.
If the orthogonal component is nonzero, normalizing it gives a unit vector $u_{2 k - 1}$ satisfying \cref{eq:projection-point-span}.
Otherwise, any unit vector orthogonal to the span can serve as $u_{2 k - 1}$.
We can then take $u_{2 k}$ to be any unit vector orthogonal to $u_1, \ldots, u_{2 k - 1}$.
These vectors exist because the orthogonal complement of the preceding $2 k - 2$ columns has dimension $(n - 1) - (2 k - 2) \ge 2$.
Then, the remaining columns complete the orthogonal matrix $U^{(k)}$, and $y^{(k)}$ is the projection $\Pi_{U_+^{(k)} \mathcal{C}_0}(x^{(k)})$.
After $\bar{I}$ is established as in \cref{line:final-instance}, $A \in \mathcal{A}_f$ returns an $\varepsilon$-stationary output after finitely many further queries on $\bar{I}$.

Given this resisting oracle, to establish the $\Omega(n)$ projection lower bound, it suffices to show the following two properties:
(i) $A$ makes a projection query rather than returning an output in each iteration of the for loop in \cref{alg:resisting-oracle}, and
(ii) The responses returned by the resisting oracle are consistent with $\bar{I} \in \mathcal{I}_{\mathrm{rot}}$.
To this end, we first prove the following lemma.
\begin{lemma}
\label{lem:projection-consistency}
  Assume that \cref{eq:projection-support-assumption} holds.
  For $k = 0, \ldots, \frac{n - 1}{2}$, suppose that \cref{alg:resisting-oracle} has defined $k$ query-response pairs $\{(x^{(j)}, y^{(j)})\}_{j = 1}^{k}$ and $U^{(k)}$.
  Then these pairs are precisely the first $k$ queries of $A$ and their responses on $(f, \delta_{U_+^{(k)} \mathcal{C}_0})$.
\end{lemma}
\begin{proof}
  Fix $k$.
  First, we show that the constructed history is consistent with $(f, \delta_{U_+^{(k)} \mathcal{C}_0})$.
  In particular, for all $j=1, \ldots, k$, we have to show that
  \begin{equation}
    y^{(j)} =
    \Pi_{U_+^{(j)} \mathcal{C}_0}(x^{(j)}) = \Pi_{U_+^{(k)} \mathcal{C}_0}(x^{(j)}).
    \label{eq:projection-fixed-response}
  \end{equation}
  Let $e_1, \ldots, e_{n - 1}$ be the standard basis vectors of $\mathbb{R}^{n - 1}$.
  By the definition of $U_+^{(j)}$ in \cref{eq:rotated-projection-body}, \cref{eq:projection-point-span}, the orthogonality of $U^{(j)}$, and the definition of $E_{2j}$ in \cref{eq:coordinate-subspace}, we have
  \begin{equation}
    (U_+^{(j)})^\top x^{(j)}
     = \begin{bmatrix}
        x_1^{(j)} \\ (U^{(j)})^\top x^{(j)}_{2:n}
      \end{bmatrix}
     = \begin{bmatrix}
        x_1^{(j)} \\
        \displaystyle\sum_{i = 1}^{2 j - 1} (u_i^\top x_{2:n}^{(j)}) e_i
      \end{bmatrix}
    \in E_{2 j}.
    \label{eq:rotated-query-support}
  \end{equation}
  Then, we have
  \begin{equation}
    \Pi_{\mathcal{C}_0}((U_+^{(j)})^\top x^{(j)})
    \in \Pi_{\mathcal{C}_0}(E_{2 j})
    \subseteq E_{2 j + 1}. \qquad (\text{\cref{eq:rotated-query-support,eq:projection-support-assumption}})
    \label{eq:rotated-projection-support}
  \end{equation}
  Since $j \le k$, $U^{(j)}$ and $U^{(k)}$ share their first $2 j$ columns, and both rotations fix the first coordinate.
  Thus, by \cref{eq:rotated-projection-support}, $U_+^{(j)} \Pi_{\mathcal{C}_0}((U_+^{(j)})^\top x^{(j)}) = U_+^{(k)} \Pi_{\mathcal{C}_0}((U_+^{(j)})^\top x^{(j)})$.
  Also, since $(U_+^{(j)})^\top x^{(j)}$ depends only on the first $2 j - 1$ columns of $U^{(j)}$ as shown in \cref{eq:rotated-query-support}, $(U_+^{(j)})^\top x^{(j)} = (U_+^{(k)})^\top x^{(j)}$.
  Now, the projection transformation rule and these observations imply that
  \begin{align*}
    \Pi_{U_+^{(j)} \mathcal{C}_0}(x^{(j)})
    &= U_+^{(j)} \Pi_{\mathcal{C}_0}((U_+^{(j)})^\top x^{(j)})
    = U_+^{(k)} \Pi_{\mathcal{C}_0}((U_+^{(j)})^\top x^{(j)}) \\
    &= U_+^{(k)} \Pi_{\mathcal{C}_0}((U_+^{(k)})^\top x^{(j)})
    = \Pi_{U_+^{(k)} \mathcal{C}_0}(x^{(j)}).
  \end{align*}
  This proves \cref{eq:projection-fixed-response} for all $j=1, \ldots, k$.

  Next, let us finish the proof by showing that $\{(x^{(j)}, y^{(j)})\}_{j = 1}^{k}$ are the first $k$ queries of $A$ and their responses on this instance.
  We argue by induction on $j = 0, \ldots, k$.
  The base case is trivial.
  If the first $j - 1$ pairs are the same ($j = 1, \ldots, k$), the same initial inputs and query-response history determine the same query $x^{(j)}$ since $A$ is deterministic (see \cref{sec:model}).
  Its response is $y^{(j)}$ by \cref{eq:projection-fixed-response}, completing the induction and the proof.
\end{proof}

We now prove the $\Omega(n)$ projection lower bound using the resisting oracle.

\begin{lemma}
\label{lem:projection-rotation}
  Assume that \cref{eq:projection-support-assumption,eq:projection-residual-assumption} hold.
  For every $A \in \mathcal{A}_f(\mathcal{I}_{\mathrm{rot}}, \varepsilon)$, there exists $\bar{I} \in \mathcal{I}_{\mathrm{rot}}$ such that
  \begin{equation*}
    N_g(A, \bar{I}) \ge \frac{n - 1}{2}.
  \end{equation*}
\end{lemma}
\Needspace{6\baselineskip}
\begin{proof}
  Fix $A$.
  It suffices to show properties (i) and (ii) stated above.

  We first show (i) by induction.
  At the start of iteration $k$ ($k = 1, \ldots, \frac{n - 1}{2}$), suppose that $k - 1$ projection queries and responses have occurred, fixing the first $2 k - 2$ columns of $U^{(k - 1)}$.
  By \cref{lem:projection-consistency}, the preceding history is consistent with $(f, \delta_{U_+^{(k - 1)} \mathcal{C}_0})$.
  Thus, $A$ is defined on this history and returns either a projection query or an output.
  Call this point $x$.
  Suppose for contradiction that $x$ is an output.
  Choose $u_{2 k - 1}$ as described above for \cref{line:projection-query-column}, applied to this $x$.
  Since $n$ is odd and $k \le \frac{n - 1}{2}$, we have $2 k - 1 < n - 1$, so we can choose the remaining columns $u_{2 k}, \ldots, u_{n - 1}$ so that $U \coloneqq [u_1 \ \cdots \ u_{n - 1}]$ is orthogonal.
  Since $u_{n - 1}$ is orthogonal to $x_{2:n}$ by \cref{eq:projection-point-span},
  \begin{equation}
    [U_+^\top x]_n
    = u_{n - 1}^\top
    x_{2:n} = 0.
    \label{eq:projection-output-zero}
  \end{equation}
  For all $j = 1, \ldots, k - 1$, $U^{(j)}$ and this $U$ share their first $2 j$ columns.
  Thus, the same argument establishing \cref{eq:projection-fixed-response} gives $y^{(j)} = \Pi_{U_+ \mathcal{C}_0}(x^{(j)})$ for all $j = 1, \ldots, k - 1$.
  By determinism of $A$, the preceding $k - 1$ pairs are also the first $k - 1$ query-response pairs of $A$ on $(f, \delta_{U_+ \mathcal{C}_0})$.
  The initial inputs and history are therefore unchanged, so $A$ returns the same output $x$ on $(f, \delta_{U_+ \mathcal{C}_0})$, and $x$ must be $\varepsilon$-stationary.
  By the orthogonality of $U$, \cref{eq:known-objective}, and \cref{eq:normal-cone-definition}, we have $\nabla f(x) = U_+ \nabla f(U_+^\top x)$ and $N_{U_+ \mathcal{C}_0}(x) = U_+ N_{\mathcal{C}_0}(U_+^\top x)$ for any $x \in \mathbb{R}^n$. 
  Thus,
  \begin{align*}
    \varepsilon \ge {} & \dist \qty(
    0, \nabla f(x) + N_{U_+ \mathcal{C}_0}(x)
    ) & & \text{(\cref{eq:constrained-stationary})} \\
    = {} &
    \dist \qty(
    0, \,
    U_+ \qty[
        \nabla f(U_+^\top x)
        + N_{\mathcal{C}_0}(U_+^\top x)
        ]
    )
           & & \text{(orthogonality)} \\
    = {} &
    \dist \qty(
    0, \nabla f(U_+^\top x)
    + N_{\mathcal{C}_0}(U_+^\top x)
    )
           & & \text{(orthogonal invariance)} \\
    > {} & \varepsilon,
           & & \text{(\cref{eq:projection-output-zero,eq:projection-residual-assumption})}
  \end{align*}
  which is a contradiction.
  Therefore, $x$ is the projection query.
  The column choices and projection response are well defined as explained above, completing the induction.

  We next show (ii).
  Let $\bar{I}$ be the instance defined in \cref{line:final-instance}.
  By \cref{lem:projection-consistency}, the constructed $\frac{n - 1}{2}$ pairs are the first $\frac{n - 1}{2}$ query-response pairs of $A$ on $\bar{I}$.
  Hence, $N_g(A, \bar{I}) \ge \frac{n - 1}{2}$, completing the proof.
\end{proof}

\subsection{Construction of the feasible set}
\label{sec:projection-construction}

The remaining task to prove the lower bound is to construct the original feasible set $\mathcal{C}_0$ satisfying \cref{eq:projection-support-assumption,eq:projection-residual-assumption}.
In this subsection, we construct $\mathcal{C}_0$.
To this end, we use the smooth zero-chain \citep{carmonLowerBoundsFinding2020}.
For $s \in \mathbb{R}$, define the nonnegative functions
\begin{equation*}
  \Psi(s) \coloneqq
  \begin{cases}
    0 & s \le \frac{1}{2}, \\
    \exp \qty(1 - (2 s - 1)^{-2}) & s > \frac{1}{2},
  \end{cases}
  \qquad
  \Phi(s) \coloneqq \sqrt{\mathrm{e}} \int_{-\infty}^s \exp(-\frac{u^2}{2}) \dd{u}
\end{equation*}
and, for $z \in \mathbb{R}^{n - 1}$, define the smooth zero-chain $\bar{h}\colon \mathbb{R}^{n - 1} \to \mathbb{R}$ by
\begin{equation}
  \bar{h}(z) \coloneqq - \Psi(1) \Phi(z_1)
  + \sum_{i = 2}^{n - 1} \qty\big(\Psi(-z_{i - 1}) \Phi(-z_i) - \Psi(z_{i - 1}) \Phi(z_i)).
  \label{eq:standard-chain}
\end{equation}
This is the function $\bar{f}_{n - 1}$ in \citep[eq.~(10)]{carmonLowerBoundsFinding2020}.
Let $C \ge 4$ be a dimension-independent constant so that, for every $z \in \mathbb{R}^{n - 1}$, the following bounds hold:
\begin{equation}
  \abs{\bar{h}(z)} \le \frac{C(n - 1)}{4}, \qquad
  \norm{\nabla \bar{h}(z)}_\infty \le \frac{C}{4}, \qquad
  \norm{\nabla^2 \bar{h}(z)} \le \frac{C}{4}.
  \label{eq:chain-bounds}
\end{equation}
Here, the bounds on $\bar{h}$, $\nabla \bar{h}$, and $\nabla^2 \bar{h}$ follow from the definition and \citep[Lemma~1]{carmonLowerBoundsFinding2020}, \citep[proof of Lemma~3(ii) in Appendix~B.2]{carmonLowerBoundsFinding2020}, and \citep[Lemma~3(iii)]{carmonLowerBoundsFinding2020}, respectively.
Then, fix
\begin{equation}
  \sigma \coloneqq \frac{1}{2 C^{3/2} \sqrt{n - 1}}.
  \label{eq:def-sigma}
\end{equation}
Now, we can define the perturbation function $h \colon \mathbb{R}^n \to \mathbb{R}$ (see \cref{fig:projection_set_3d}(b)), independent of $x_1$, and the original feasible set $\mathcal{C}_0$ (see \cref{fig:projection_set_3d}(a)) by
\begin{gather}
  h(x) \coloneqq \frac{\sigma^2}{C} \bar{h}(x_2/\sigma, \ldots, x_n/\sigma),
  \label{eq:def-h} \\
  a(x) \coloneqq \frac{1}{2} \norm{x}^2 - \frac{1}{2} + \frac{1}{16 C^3} + h(x), \qquad
  \mathcal{C}_0 \coloneqq \{x \in \mathbb{R}^n \mid a(x) \le 0\}.
  \label{eq:def-a}
\end{gather}
For later use, we show that $\mathcal{C}_0$ satisfies the following properties.
\begin{lemma}
  \label{lem:embedding-bounds}
  The perturbation $h$ satisfies
  \begin{equation}
    \abs{h(x)} \le \frac{1}{16 C^3}, \qquad
    \norm{\nabla h(x)}_\infty \le \frac{\sigma}{4}, \qquad
    \norm{\nabla h(x)} \le \frac{1}{8 C^{3/2}}.
    \label{eq:embedding-bounds}
  \end{equation}
  The defining function $a$ of $\mathcal{C}_0$ is convex and satisfies
  \begin{equation}
    a(0_n) < 0, \qquad
    \norm{\nabla a(x)} \le 2 \qquad\text{for all } x \in \mathcal{C}_0.
    \label{eq:defining-function-properties}
  \end{equation}
  The set $\mathcal{C}_0$ is closed and convex, contains $x^{(0)} = 0_n$, and satisfies $\norm{x} \le 1$ for every $x \in \mathcal{C}_0$.
  Moreover, $f(x^{(0)}) - \inf_{x \in \mathcal{C}_0} f(x) \le 1$.
\end{lemma}
\begin{proof}
  By \cref{eq:def-h}, we can omit the first component $[\nabla h(x)]_1=0$ when computing its norms, and the same holds for $\nabla^2 h(x)$.
  The chain rule, \cref{eq:chain-bounds}, and \cref{eq:def-sigma} give 
  \begin{gather*}
    \abs{h(x)} = \frac{\sigma^2}{C} \abs{\bar{h}(x_{2:n}/\sigma)} \le \frac{\sigma^2}{C} \frac{C(n - 1)}{4} = \frac{1}{4C^3 (n-1)} \frac{n-1}{4} = \frac{1}{16 C^3}, \notag \\
    \norm{\nabla h(x)}_\infty = \frac{\sigma}{C} \norm{\nabla \bar{h}(x_{2:n}/\sigma)}_\infty \le \frac{\sigma}{4}, \qquad
    \norm{\nabla^2 h(x)} = \frac{1}{C} \norm{\nabla^2 \bar{h}(x_{2:n}/\sigma)} \le \frac{1}{4}, \\
    \norm{\nabla h(x)} \le \sqrt{n - 1} \norm{\nabla h(x)}_\infty \le \sqrt{n - 1} \cdot \frac{\sigma}{4} = \frac{1}{8 C^{3/2}}, \qquad ([\nabla h(x)]_1 = 0)
  \end{gather*}
  which proves \cref{eq:embedding-bounds}.
  By the definition of $a$ in \cref{eq:def-a}, $\nabla^2 a(x) = I_n + \nabla^2 h(x)$.
  Since $\norm{\nabla^2 h(x)} \le \frac{1}{4}$, we have $\frac{3}{4}I_n \preceq \nabla^2 a(x) \preceq \frac{5}{4}I_n$ for every $x$ and thus $a$ is convex. 
  Since $a$ is continuous and convex, $\mathcal{C}_0$ is closed and convex.
  By \cref{eq:def-a}, \cref{eq:embedding-bounds}, and $C \ge 4$, 
  \begin{equation*}
    a(0_n) \le 0 - \frac{1}{2} + \frac{1}{16 C^3} + \frac{1}{16 C^{3}} < 0,
  \end{equation*}
  which gives $x^{(0)} = 0_n \in \operatorname{int} \mathcal{C}_0$.
  For $x \in \mathcal{C}_0$, the definition of $a$ in \cref{eq:def-a} gives
  \begin{equation*}
    \norm{x}^2 = 1 + 2 a(x) - \frac{1}{8 C^3} - 2 h(x) \le 1 - \frac{1}{8 C^3} - 2h(x) \le 1. \qquad (\text{$a(x) \le 0$, \cref{eq:embedding-bounds}})
  \end{equation*}
  The definition of $a$ in \cref{eq:def-a} gives $\nabla a(x) = x + \nabla h(x)$.
  For $x \in \mathcal{C}_0$, the triangle inequality, the bound $\norm{x} \le 1$ just proved, \cref{eq:embedding-bounds}, and $C \ge 4$ give
  \begin{equation*}
    \norm{\nabla a(x)} = \norm{x + \nabla h(x)} \le \norm{x} + \norm{\nabla h(x)}
    \le 1 + \frac{1}{8 C^{3/2}} \le 2.
  \end{equation*}
  Finally, completing the square in the definition of $f$ in \cref{eq:known-objective} gives, for $x \in \mathcal{C}_0$,
  \begin{equation*}
    f(x)
      = x_1 - \frac{1}{2}\qty(\norm{x}^2 - x_1^2)
      = \frac{1}{2}(x_1 + 1)^2 - \frac{1}{2} - \frac{1}{2} \norm{x}^2
      \ge -1. \qquad (\norm{x} \le 1)
  \end{equation*}
  Since $f(x^{(0)}) = f(0_n) = 0$, we have $f(x^{(0)}) - \inf_{x \in \mathcal{C}_0} f(x) \le 1$.
\end{proof}

\subsection{Projection and stationarity bounds}
\label{sec:stationarity-obstruction}

Next, we verify that the original feasible set $\mathcal{C}_0$ satisfies the two conditions \cref{eq:projection-support-assumption,eq:projection-residual-assumption}.

\begin{lemma}
  \label{lem:projection-response}
  The set $\mathcal{C}_0$ satisfies \cref{eq:projection-support-assumption}, that is, for every $m=1, \ldots, n - 1$,
  \begin{equation*}
    \Pi_{\mathcal{C}_0}(E_m) \subseteq E_{m + 1}.
  \end{equation*}
\end{lemma}
\begin{proof}
  Let $x \in E_m$ (see \cref{eq:coordinate-subspace} for the definition) and $\bar{x} \coloneqq \Pi_{\mathcal{C}_0}(x)$.
  By \cref{lem:embedding-bounds}, $a$ is convex and $a(0_n) < 0$, so the convex inequality KKT conditions~\citep[section~5.5.3]{Boyd_Vandenberghe_2004} give a multiplier $\lambda \ge 0$ such that
  \begin{equation*}
    x - \bar{x} = \lambda \nabla a(\bar{x})
    = \lambda \qty(\bar{x} + \nabla h(\bar{x})). \qquad (\text{definition of $a$ in \cref{eq:def-a}})
  \end{equation*}
  For all $i=m + 1, \dots, n$, we have $x_i = 0$ since $x \in E_m$, so taking components gives
  \begin{equation}
    \bar{x}_i = -\frac{\lambda}{1 + \lambda} [\nabla h(\bar{x})]_i
    \qquad\text{for all } i=m + 1, \dots, n.
    \label{eq:projection-tail-kkt}
  \end{equation}
  Combining \cref{eq:projection-tail-kkt} with \cref{lem:embedding-bounds} gives
  $\abs{\bar{x}_i/\sigma} \le \frac{1}{\sigma} \norm{\nabla h(\bar{x})}_\infty \le \frac{1}{4} \le \frac{1}{2}$.
  Thus, for all $i=m+2,\dots,n$, both $\pm \bar{x}_{i - 1}/\sigma$ and $\pm \bar{x}_i/\sigma$ are at most $\frac{1}{2}$.
  Moreover, $\Psi(s) = \Psi'(s) = 0$ for $s$ at most $\frac{1}{2}$~\citep[Lemma~1(i)]{carmonLowerBoundsFinding2020}.
  Differentiating \cref{eq:standard-chain,eq:def-h} shows that every term in $[\nabla h(\bar{x})]_i$ contains either $\Psi(\pm \bar{x}_{i - 1}/\sigma)$ or $\Psi'(\pm \bar{x}_i/\sigma)$ as a factor.
  These factors are zero by the preceding bounds, so $[\nabla h(\bar{x})]_i = 0$ and hence $\nabla h(\bar{x}) \in E_{m + 1}$~\citep[proof of Lemma~2]{carmonLowerBoundsFinding2020}.
  The KKT conditions then give
  \begin{equation*}
    (1 + \lambda) \bar{x} = x - \lambda \nabla h(\bar{x}) \in E_m \cup E_{m + 1} = E_{m + 1},
  \end{equation*}
  which implies $\bar{x} = \Pi_{\mathcal{C}_0}(x) \in E_{m + 1}$, completing the proof.
\end{proof}

\begin{lemma}
  \label{lem:stationarity}
  The set $\mathcal{C}_0$ satisfies \cref{eq:projection-residual-assumption} for every $0 < \varepsilon \le \frac{\sigma}{4 C}$, that is, for every $x \in \mathbb{R}^n$ with $x_n = 0$,
  \begin{equation*}
    \dist(0, \nabla f(x) + N_{\mathcal{C}_0}(x)) > \varepsilon.
  \end{equation*}
\end{lemma}
\begin{proof}
  Fix $0 < \varepsilon \le \frac{\sigma}{4 C} < 1$ and let $x \in \mathbb{R}^n$ satisfy $x_n = 0$.
  Outside $\mathcal{C}_0$ the residual is infinite, and in $\operatorname{int} \mathcal{C}_0$ the residual equals $\norm{\nabla f(x)} \ge \abs{[\nabla f(x)]_1} = 1 > \varepsilon$, proving the claim.
  It therefore suffices to consider the boundary $x \in \partial \mathcal{C}_0$.
  Since $a$ is convex and $a(0_n) < 0$ by \cref{eq:defining-function-properties}, the normal cone is $\{\lambda \nabla a(x) \mid \lambda \ge 0\}$.
  Thus, we have to show that
  \begin{equation*}
    \dist(0, \nabla f(x) + N_{\mathcal{C}_0}(x))
    = \inf_{\lambda \ge 0} \norm{\nabla f(x) + \lambda \nabla a(x)}
    > \varepsilon.
  \end{equation*}

  Fix $\lambda \ge 0$.
  For the given $\lambda$, define the residual map $r \colon \mathbb{R}^n \to \mathbb{R}^n$ by
  \begin{equation*}
    r(x) \coloneqq \nabla f(x) + \lambda \nabla a(x)
    = \begin{bmatrix}
        1 + \lambda [\nabla a(x)]_1 \\
        -x_{2:n} + \lambda [\nabla a(x)]_{2:n}
      \end{bmatrix}.
    \qquad (\text{definition of $f$ in \cref{eq:known-objective}})
  \end{equation*}
  If $[\nabla a(x)]_1 = x_1$ is nonnegative, since $\lambda \geq 0$, we have $\norm{r(x)} \ge [r(x)]_1 \ge 1 > \varepsilon$.
  Hence we assume $x_1 < 0$.
  To eliminate $\lambda$, define
  \begin{equation*}
    w  \coloneqq [r(x)]_1 [\nabla a(x)]_{2:n} - [\nabla a(x)]_1 [r(x)]_{2:n} \in \mathbb{R}^{n - 1}.
  \end{equation*}
  By definition, we have
  \begin{align*}
    \norm{w}
    &\le \abs{[r(x)]_1} \norm{[\nabla a(x)]_{2:n}} + \abs{[\nabla a(x)]_1} \norm{[r(x)]_{2:n}} && \text{(triangle inequality)} \\
    &\le \norm{\nabla a(x)} \norm{r(x)} \le 2 \norm{r(x)}. && \text{(Cauchy--Schwarz, \cref{eq:defining-function-properties})}
  \end{align*}
  This $w$ is independent of the given $\lambda$, and if we can show that $\norm{w} > \frac{\sigma}{2 C}$, then
  \begin{equation*}
    \dist(0, \nabla f(x) + N_{\mathcal{C}_0}(x))
    = \inf_{\lambda \ge 0} \norm{r(x)}
    \ge \frac{\norm{w}}{2} > \frac{\sigma}{4 C} \ge \varepsilon,
  \end{equation*}
  deriving the desired lower bound.
  Thus, it suffices to show $\norm{w} > \frac{\sigma}{2 C}$.
  To establish this lower bound on $\norm{w}$, we write
  \begin{align}
    w &= (1 + \lambda [\nabla a(x)]_1) [\nabla a(x)]_{2:n} - [\nabla a(x)]_1 (-x_{2:n} + \lambda [\nabla a(x)]_{2:n}) \notag \\
    &= [\nabla a(x)]_{2:n} + [\nabla a(x)]_1 x_{2:n} \notag\\
    &= [\nabla h(x)]_{2:n} + (1 + x_1) x_{2:n}. \qquad (\text{definition of $a$ in \cref{eq:def-a}})
    \label{eq:projection-tangential-vector}
  \end{align}

  First, suppose that $1 + x_1 \le \frac{1}{2 C}$.
  By \citep[Lemma~2]{carmonLowerBoundsFinding2020}, if $z \in \mathbb{R}^{n - 1}$ satisfies $\abs{z_i} < 1$ for some $i$, then there exists $j \le i$ such that $\abs{z_j} < 1$ and $\abs{[\nabla \bar{h}(z)]_j} > 1$.
  Applying this property to $z = x_{2:n}/\sigma$ with $i = n - 1$, since $x_n = 0$, and using $[\nabla h(x)]_{j + 1} = \frac{\sigma}{C} [\nabla \bar{h}(x_{2:n}/\sigma)]_j$ from the definition of $h$ in \cref{eq:def-h}, we obtain an index $j < n$ such that $\abs{x_{j + 1}} < \sigma$ and $\abs{[\nabla h(x)]_{j + 1}} > \frac{\sigma}{C}$.
  For this index $j$, \cref{eq:projection-tangential-vector} and the triangle inequality give the desired lower bound on $\norm{w}$:
  \begin{equation*}
    \norm{w}
    \ge \abs{w_j}
    \ge \abs{[\nabla h(x)]_{j + 1}} - (1 + x_1) \abs{x_{j + 1}}
    > \frac{\sigma}{C} - \frac{\sigma}{2 C}
    = \frac{\sigma}{2 C}.
  \end{equation*}
  Here, we used $1 + x_1 \ge 0$, since $\norm{x} \le 1$ by \cref{lem:embedding-bounds}.

  Next, suppose that $1 + x_1 > \frac{1}{2 C}$.
  Since $x_1 < 0$, we have $1 - x_1 > 1$ and hence $(1 - x_1)(1 + x_1) > \frac{1}{2 C}$.
  Thus, we have
  \begin{flalign}
    \norm{x_{2:n}}^2
    &= (1 - x_1)(1 + x_1) - \frac{1}{8 C^3} - 2 h(x)
    & \mathllap{\text{($a(x) = 0$ since $x \in \partial \mathcal{C}_0$, \cref{eq:def-a})}%
      \ifdefined\arxivversion\hspace{3.5em}\fi} &\notag \\
    &> \frac{1}{2 C} - \frac{1}{8 C^3} - \frac{1}{8 C^3} \ge \frac{1}{4 C}.
    & \mathllap{\text{($(1 - x_1)(1 + x_1) > \tfrac{1}{2C}$, \cref{eq:embedding-bounds}, $C \ge 1$)}%
      \ifdefined\arxivversion\hspace{3.5em}\fi} &
    \label{eq:projection-coordinate-lower-bound}
  \end{flalign}
  Then, we can obtain the desired lower bound on $\norm{w}$,
  \begin{align*}
    \norm{w}
    &\ge - \norm{\nabla h(x)} + (1 + x_1) \norm{x_{2:n}}
    && \text{(\cref{eq:projection-tangential-vector}, triangle inequality)} \notag \\
    &> - \frac{1}{8 C^{3/2}} + \frac{1}{2 C} \sqrt{\frac{1}{4 C}}
    && \text{(\cref{eq:embedding-bounds}, $1 + x_1 > \tfrac{1}{2C}$, \cref{eq:projection-coordinate-lower-bound})} \notag \\
    &= \frac{1}{8 C^{3/2}}
    = \frac{\sigma}{2 C} \frac{C \sqrt{n - 1}}{2} \ge \frac{\sigma}{2 C},
    && \text{(\cref{eq:def-sigma}, $n \ge 5$, $C \ge 1$)}
  \end{align*}
  which concludes the proof.
\end{proof}

\subsection{Main results and consequences}
\label{sec:projection-main}

Lastly, we combine the previous lemmas to prove the lower bound on the projection complexity, and then derive some consequences.
Recall that $\mathcal{I}_1(1; 1)$ is the class defined in \cref{eq:problem-class} with initial gap at most $1$ and $\Lip(\nabla f) \le 1$.

\begin{proposition}
\label{prop:projection-lower}
  Using $f$ in \cref{eq:known-objective} and $\mathcal{C}_0$ constructed above, define
  \begin{equation*}
      \mathcal{I}_{\mathrm{proj}}
      \coloneqq \left\{(f, \delta_{U_+ \mathcal{C}_0}) \;\middle|\;
        n \ge 5 \text{ is odd}, \;
        U \in \mathbb{R}^{(n - 1) \times (n - 1)}\text{ is orthogonal}
      \right\}
      \subseteq \mathcal{I}_1(1; 1).
  \end{equation*}
  There exist $c_0, \varepsilon_0 > 0$ such that for every $0 < \varepsilon \le \varepsilon_0$,
  \begin{equation*}
    \inf_{A \in \mathcal{A}_f(\mathcal{I}_{\mathrm{proj}}, \varepsilon)}
    \sup_{I \in \mathcal{I}_{\mathrm{proj}}}
    N_g(A, I) \ge c_0 \varepsilon^{-2}.
  \end{equation*}
\end{proposition}
\begin{proof}
  Set $\varepsilon_0 = \frac{1}{16 C^{5/2}}$ and $c_0 = \varepsilon_0^2$.
  Since $f(U_+ x) = f(x)$ by \cref{eq:known-objective}, \cref{lem:embedding-bounds} gives an initial gap of at most $1$ on $U_+ \mathcal{C}_0$.
  As $\Lip(\nabla f) = 1$, we have $\mathcal{I}_{\mathrm{proj}} \subseteq \mathcal{I}_1(1; 1)$.
  Fix $0 < \varepsilon \le \varepsilon_0$ and $A \in \mathcal{A}_f(\mathcal{I}_{\mathrm{proj}}, \varepsilon)$, and choose the odd dimension $n = 3 + 2 \left \lfloor(\varepsilon_0/\varepsilon)^2 \right \rfloor \ge 5$.
  Since $\varepsilon \le \varepsilon_0$, we have $n - 1 \le 2 + 2(\varepsilon_0/\varepsilon)^2 \le 4(\varepsilon_0/\varepsilon)^2$, and hence the accuracy condition in \cref{lem:stationarity} holds:
  \begin{equation*}
    \frac{\sigma}{4 C}
    = \frac{1}{8 C^{5/2} \sqrt{n - 1}}
    = \frac{2 \varepsilon_0}{\sqrt{n - 1}}
    \ge \frac{2 \varepsilon_0}{2 \varepsilon_0/\varepsilon}
    = \varepsilon.
    \qquad (\text{definitions of $\sigma$ and $\varepsilon_0$})
  \end{equation*}
  By \cref{lem:projection-response,lem:stationarity}, the hypotheses of \cref{lem:projection-rotation} hold at accuracy $\varepsilon$.
  That lemma therefore yields an instance $I \in \mathcal{I}_{\mathrm{proj}}$ such that $N_g(A, I) \ge \frac{n - 1}{2} = 1 + \left \lfloor(\varepsilon_0/\varepsilon)^2 \right \rfloor \ge c_0 \varepsilon^{-2}$.
  This proves the claimed lower bound.
\end{proof}

Now, we extend this lower bound to more general instances by scaling the objective and feasible set.
For scaling parameters $\Delta, s > 0$, replace an instance $(f, \delta_{\mathcal{C}}) \in \mathcal{I}_1(1; 1)$ from \cref{prop:projection-lower} with $(\Delta f(\cdot/s), \delta_{s \mathcal{C}})$.
The scaled instance has initial gap at most $\Delta$, and we specify the Lipschitz bounds below.
Objective oracle responses transform by the chain rule, while $\Pi_{s \mathcal{C}}(s x) = s \Pi_{\mathcal{C}}(x)$, so each oracle call can be simulated in either direction with one call.
Moreover, since $N_{s \mathcal{C}}(s x) = N_{\mathcal{C}}(x) = \frac{\Delta}{s} N_{\mathcal{C}}(x)$, for every $x \in \mathcal{C}$ we have
\begin{equation*}
  \dist(0, \nabla f(x) + N_{\mathcal{C}}(x))
  = \frac{s}{\Delta}
  \dist\Bigl(0, \frac{\Delta}{s} \nabla f(x) + N_{s \mathcal{C}}(s x)\Bigr),
\end{equation*}
where the left-hand side is the first-order stationarity residual of the original instance and the $\dist(\cdot)$ on the right-hand side is that of the scaled instance.
Thus an $\varepsilon$-stationary point of the scaled instance can be rescaled to an $\frac{s}{\Delta}\varepsilon$-stationary point of the original instance.
This argument transfers the lower bound to the scaled instances and yields the following consequences of \cref{prop:projection-lower}, mentioned in \cref{sec:intro}.

\begin{theorem}
\label{thm:proximal-complexity}
  Let $c_0$ and $\varepsilon_0$ be as in \cref{prop:projection-lower}.
  Fix integers $r \ge q \ge 1$ and positive $\Delta, L_1, L_r$, and write $\mathcal{I} \coloneqq \mathcal{I}_r(\Delta; L_1, L_r)$.
  For every $0 < \varepsilon \le \varepsilon_0 \sqrt{\Delta L_1}$,
  \begingroup
  \thickmuskip=4mu plus 5mu
  \begin{equation*}
    c_0 \Delta L_1 \varepsilon^{-2}
    \le \inf_{A \in \mathcal{A}_f(\mathcal{I}, \varepsilon)}
    \sup_{I \in \mathcal{I}} N_g(A, I)
    \le \inf_{A \in \mathcal{A}^{(q)}(\mathcal{I}, \varepsilon)}
    \sup_{I \in \mathcal{I}} N_g(A, I).
  \end{equation*}
  \endgroup
  The lower bound holds with a known quadratic objective and $g = \delta_{\mathcal{C}}$.
\end{theorem}
\begin{proof}
  Fix $0 < \varepsilon \le \varepsilon_0 \sqrt{\Delta L_1}$ and $A \in \mathcal{A}_f(\mathcal{I}, \varepsilon)$.
  Set $s = \sqrt{\Delta/L_1}$ in the scaling argument.
  The gradient Lipschitz constant is $\Delta/s^2 = L_1$, and all higher derivatives have Lipschitz constant zero.
  Thus the scaled instances belong to $\mathcal{I}$.
  Define $\eta \coloneqq \frac{s}{\Delta} \varepsilon = \frac{\varepsilon}{\sqrt{\Delta L_1}} \le \varepsilon_0$.
  Rescaling the algorithm $A$ as discussed above gives an algorithm for the original instances at accuracy $\eta$ with the same proximal count.
  Thus, \cref{prop:projection-lower} gives $N_g \ge c_0 \eta^{-2} = c_0 \Delta L_1 \varepsilon^{-2}$, proving the first inequality.
  Since $f$ is known, every objective query can be answered, which proves the second inequality without additional proximal calls.
\end{proof}

\begin{corollary}
\label{cor:unbounded-proximal}
  Fix an integer $q \ge 2$ and positive $\Delta, L_q$.
  Write $\mathcal{I} \coloneqq \hat{\mathcal{I}}_q(\Delta; L_q)$.
  For every $\varepsilon > 0$,
  \begin{equation*}
    \inf_{A \in \mathcal{A}_f(\mathcal{I}, \varepsilon)}
    \sup_{I \in \mathcal{I}}
    N_g(A, I)
    = \inf_{A \in \mathcal{A}^{(q)}(\mathcal{I}, \varepsilon)}
    \sup_{I \in \mathcal{I}}
    N_g(A, I) = +\infty.
  \end{equation*}
\end{corollary}
\begin{proof}
  The hard instances in \cref{thm:proximal-complexity} with any $L_1 > 0$ belong to $\hat{\mathcal{I}}_q(\Delta; L_q)$ because $\Lip(\nabla^q f) = 0$.
  Fix $A \in \mathcal{A}_f(\mathcal{I}, \varepsilon)$.
  For this same algorithm, \cref{thm:proximal-complexity} applies for every sufficiently large $L_1$, since $\varepsilon \le \varepsilon_0 \sqrt{\Delta L_1}$.
  The lower bound $c_0 \Delta L_1 \varepsilon^{-2}$ tends to $+\infty$ as $L_1 \to +\infty$, proving the claim.
  The conclusion for $\mathcal{A}^{(q)}(\mathcal{I}, \varepsilon)$ follows by simulating objective queries using the known formula of $f$.
\end{proof}

\Needspace{4\baselineskip}
\section{Objective oracle complexity}
\label{sec:objective-complexity}

In this section, we prove an $\Omega(\varepsilon^{-2})$ objective lower bound for arbitrary deterministic first-order algorithms, even when $\mathcal{C}$ is known.

\subsection{Proof outline}
\label{sec:obj-outline}

\begin{figure}[tbp]
  \centering
  \includegraphics[width=\linewidth]{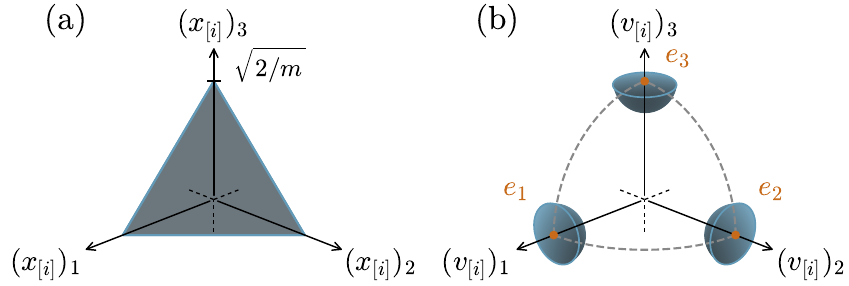}
  \caption{\textup{(a)} A three-dimensional illustration of one simplex factor of $\mathcal{C}$.
    \textup{(b)} A three-dimensional illustration of the direction set $\mathcal{V}$, with the standard basis vectors marked in orange.
    The resisting oracle chooses each $v_{[i]}$ from $\mathcal{V}$.}
  \label{fig:objective-sets}
\end{figure}

We first outline the proof.
Fix integers $n,m\ge 2$ with $n=16m^2$ and $\varepsilon>0$ in a range specified later.
In this section, we partition $x \in \mathbb{R}^n$ into $m$ blocks of size $16 m$:
\begin{equation*}
  x = (x_{[1]}, \ldots, x_{[m]})
  \quad\text{with}\quad
  x_{[i]} \in \mathbb{R}^{16m} \qquad\text{for all } i = 1, \ldots, m.
\end{equation*}
Let $\mathbb{R}_+^n$ be the nonnegative orthant.
Define the known feasible polytope $\mathcal{C} \subseteq \mathbb{R}_+^n$ as
\begin{equation}
  \mathcal{C} \coloneqq \left\{x \in \mathbb{R}_+^{n} \;\middle|\; \sum_{j = 1}^{16m} (x_{[i]})_j \le \sqrt{2/m} \text{ for all } i = 1, \ldots, m\right\}.
  \label{eq:obj-product-simplex}
\end{equation}
Here, \cref{fig:objective-sets}(a) illustrates one factor of $\mathcal{C}$.
The algorithm is given this formula and the initial point $x^{(0)} = 0_n$.
To formulate the objective function $f$, define $\mathcal{V} \subseteq \mathbb{R}^{16m}$ as a nonempty direction set, illustrated in \cref{fig:objective-sets}(b) and specified in \cref{sec:obj-construction}.
For $v = (v_{[1]}, \ldots, v_{[m]}) \in \mathcal{V}^m \subseteq \mathbb{R}^n$, define the quadratic objective $f_v \colon \mathbb{R}^n \to \mathbb{R}$ by
\begin{equation}
  f_v(x) \coloneqq -\frac{v_{[1]}^\top x_{[1]}}{\sqrt{2 m}}
  - \frac{1}{2} \sum_{i = 2}^m
  (v_{[i - 1]}^\top x_{[i - 1]}) (v_{[i]}^\top x_{[i]}).
  \label{eq:obj-unknown-quadratic}
\end{equation}
Let $\mathcal{I}_{\mathrm{dir}} \coloneqq \{(f_v, \delta_{\mathcal{C}}) \mid v \in \mathcal{V}^m\}$ be the problem class obtained by varying $v$.
To prove the lower bound, we construct a resisting oracle that forces any deterministic first-order algorithm $A$ solving every instance in $\mathcal{I}_{\mathrm{dir}}$ to make at least $m$ objective calls in the worst case.
As in \cref{sec:fixed-coordinates}, the resisting oracle is outlined below and formalized in \cref{sec:obj-key-lemmas}.
\begin{enumerate}[labelindent=0pt, leftmargin=*]
  \item Initialize $v^{(0)}$ with an arbitrary tuple in $\mathcal{V}^m$.
  \item For an objective query $x^{(k)}$, choose the next direction $v_{[k]}$ and complete the tuple $v^{(k)}$ to prevent an $\varepsilon$-stationary output, then use $(f_{v^{(k)}}(x^{(k)}), \nabla f_{v^{(k)}}(x^{(k)}))$ as the response.
  \item The remaining freedom in $v$ permits this construction for $k = 1, \ldots, m$.
  \item The construction ensures that $(f_{v^{(m)}}, \delta_{\mathcal{C}}) \in \mathcal{I}_{\mathrm{dir}}$ reproduces all responses returned so far and will serve as a hard instance for $A$.
\end{enumerate}

We assume that the direction set $\mathcal{V}$ constructed in \cref{sec:obj-construction} satisfies the following two conditions, as verified in \cref{sec:obj-information}:
For all $k = 0, \ldots, m - 1$, $i=k+1, \ldots, m$ and $x^{(1)}, \ldots, x^{(k)}, x \in \mathbb{R}^n$,
\begin{gather}
   \exists v_{[i]} \in \mathcal{V} \text{ such that }
  v_{[i]}^\top x_{[i]}^{(1)} = \cdots = v_{[i]}^\top x_{[i]}^{(k)}
  = v_{[i]}^\top x_{[i]} = 0,
  \label{eq:obj-direction-availability}\\
   v_{[m]}^\top x_{[m]} = 0
  \implies \dist(0, \nabla f_v(x) + N_{\mathcal{C}}(x)) > \frac{1}{32 \sqrt{2 m}}
 \quad \text{for all } v \in \mathcal{V}^m.
  \label{eq:obj-residual-assumption}
\end{gather}
As shown later, if the algorithm outputs $\hat{x}$ after fewer than $m$ objective calls, we can choose $v$ without changing previous responses so that $v_{[m]}^\top \hat{x}_{[m]} = 0$.
Thus, $\hat{x}$ satisfies the condition in \cref{eq:obj-residual-assumption} and cannot be $\varepsilon$-stationary when $\varepsilon \le \frac{1}{32 \sqrt{2 m}}$.
Thus, for any first-order algorithm to succeed on every instance in $\mathcal{I}_{\mathrm{dir}}$, it must make at least $m$ objective calls in the worst case.
Finally, we choose $m$ and scale the instances in \cref{sec:obj-main} to obtain the $\Omega(\varepsilon^{-2})$ objective lower bound.

\subsection{Resisting oracle and the lower bound}
\label{sec:obj-key-lemmas}

We formally construct the resisting oracle described in \cref{sec:obj-outline}, using an approach like that in \cref{sec:projection-key-lemmas}.
The pseudocode is given in \cref{alg:objective-resisting-oracle}, showing how the algorithm $A$ and the resisting oracle interact by exchanging queries $x^{(k)}$ and responses $y^{(k)}$ alternately, and how the final instance $\bar{I}$ is constructed.
Projection queries are answered using the known $\mathcal{C}$.

Let us explain the construction in \cref{alg:objective-resisting-oracle}.
As we establish later, $A$ must make an objective query $x^{(k)}$ in \cref{line:objective-next-query}, rather than return an output $\hat{x}$.
For this $x^{(k)}$, the resisting oracle fixes the next direction $v_{[k]}$ orthogonal to $x_{[k]}^{(1)}, \ldots, x_{[k]}^{(k)}$ as in \cref{line:objective-direction-update}.
The remaining blocks of $v^{(k)}$ are chosen as in \cref{line:objective-response}.
These choices are possible by \cref{eq:obj-direction-availability}, applied with $k - 1$ preceding queries and the current query $x^{(k)}$.
Then $y^{(k)}$ is the response $(f_{v^{(k)}}(x^{(k)}), \nabla f_{v^{(k)}}(x^{(k)}))$.
The directions $v_{[1]}, \ldots, v_{[k]}$ remain fixed in subsequent iterations, while the remaining blocks of $v^{(k)}$ may be chosen again.
After $\bar{I}$ is established as in \cref{line:objective-final-instance}, $A \in \mathcal{A}_{\mathcal{C}}^{(1)}$ returns an $\varepsilon$-stationary output after finitely many further queries on $\bar{I}$.

As in \cref{sec:projection-key-lemmas}, given this resisting oracle, to establish the objective lower bound, it suffices to show the following two properties:
(i) $A$ makes an objective query rather than returning an output in each iteration of the for loop in \cref{alg:objective-resisting-oracle}, and
(ii) The responses returned by the resisting oracle are consistent with $\bar{I} \in \mathcal{I}_{\mathrm{dir}}$.
As in \cref{lem:projection-consistency}, we first prove the following lemma.

\begin{algorithm}[tbp]
  \caption{Hard-instance construction via an objective resisting oracle}
  \label{alg:objective-resisting-oracle}
  \setlength{\abovedisplayskip}{2pt}
  \setlength{\belowdisplayskip}{2pt}
  \setlength{\abovedisplayshortskip}{2pt}
  \setlength{\belowdisplayshortskip}{2pt}
  \begin{algorithmic}[1]
    \STATE $v^{(0)} \gets$ an arbitrary tuple in $\mathcal{V}^m$.
    \FOR{$k = 1, \ldots, m$}
      \STATE \label[line]{line:objective-next-query} $x^{(k)} \gets$ the objective query point of $A$ given the history $\{(x^{(j)}, y^{(j)})\}_{j = 1}^{k - 1}$.
      \STATE \label[line]{line:objective-direction-update} $\phantom{y^{(k)}}\mathllap{v_{[k]}} \gets$ a direction in $\mathcal{V}$ such that $v_{[k]}^\top x_{[k]}^{(j)} = 0$ for all $j=1, \ldots, k$.
      \STATE \label[line]{line:objective-response} \continuedassignment{y^{(k)}}{$(f_{v^{(k)}}(x^{(k)}), \nabla f_{v^{(k)}}(x^{(k)}))$, where $v^{(k)} = (v_{[1]}, \ldots, v_{[k]}, *, \ldots, *) \in \mathcal{V}^m$ such that $(v_{[i]}^{(k)})^\top x_{[i]}^{(j)} = 0$ for all $i = k + 1, \ldots, m$ and $j = 1, \ldots, k$.}
    \ENDFOR
    {\RETURN \label[line]{line:objective-final-instance} $\bar{I} \coloneqq (f_{v^{(m)}}, \delta_{\mathcal{C}})$.}
  \end{algorithmic}
\end{algorithm}

\begin{lemma}
\label{lem:objective-consistency}
  For $k = 0, \ldots, m$, suppose that \cref{alg:objective-resisting-oracle} has defined $k$ query-response pairs $\{(x^{(j)}, y^{(j)})\}_{j = 1}^{k}$ and $v^{(k)}$.
  Then these pairs are precisely the first $k$ objective queries of $A$ and their responses on $(f_{v^{(k)}}, \delta_{\mathcal{C}})$.
\end{lemma}
\begin{proof}
  Fix $k$.
  First, we show that the constructed history is consistent with $(f_{v^{(k)}}, \delta_{\mathcal{C}})$.
  In particular, for all $j = 1, \ldots, k$, we have to show that
  \begin{equation}
    y^{(j)}
    = (f_{v^{(j)}}(x^{(j)}), \nabla f_{v^{(j)}}(x^{(j)}))
    = (f_{v^{(k)}}(x^{(j)}), \nabla f_{v^{(k)}}(x^{(j)})).
    \label{eq:objective-fixed-response}
  \end{equation}
  The choices in \cref{line:objective-direction-update,line:objective-response} imply that the first $j$ blocks of both $v^{(j)}$ and $v^{(k)}$ are $v_{[1]}, \ldots, v_{[j]}$.
  For either $u \in \{v^{(j)}, v^{(k)}\}$, we also have $u_{[i]}^\top x_{[i]}^{(j)} = 0$ for all $i = j, \ldots, m$.
  Hence, for $i = j + 1, \ldots, m$, the $i$th product in the definition of $f_v$ in \cref{eq:obj-unknown-quadratic} is zero at $x^{(j)}$.
  Together with the common first $j$ blocks, this proves the function-value equality in \cref{eq:objective-fixed-response}.
  The gradient of each such product is also zero by the product rule:
  \begin{align*}
    &\left.\nabla_x[(u_{[i - 1]}^\top x_{[i - 1]})(u_{[i]}^\top x_{[i]})]\right|_{x = x^{(j)}} \\
    ={}&
    (u_{[i]}^\top x_{[i]}^{(j)})
    \nabla_x(u_{[i - 1]}^\top x_{[i - 1]})
    +
    (u_{[i - 1]}^\top x_{[i - 1]}^{(j)})
    \nabla_x(u_{[i]}^\top x_{[i]})
    = 0_n. && (i = j + 1, \ldots, m)
  \end{align*}
  Thus, $\nabla f_u(x^{(j)})$ depends only on the common directions $v_{[1]}, \ldots, v_{[j]}$, proving the gradient equality and thus \cref{eq:objective-fixed-response}.
  The argument in the latter part of the proof of \cref{lem:projection-consistency} completes the proof.
\end{proof}

We now prove the objective lower bound using the resisting oracle.

\begin{lemma}
\label{lem:obj-information}
  Assume that \cref{eq:obj-direction-availability}, \cref{eq:obj-residual-assumption}, and $0 < \varepsilon \le \frac{1}{32 \sqrt{2 m}}$ hold. 
  For every $A \in \mathcal{A}_{\mathcal{C}}^{(1)}(\mathcal{I}_{\mathrm{dir}}, \varepsilon)$, there exists $\bar{I} \in \mathcal{I}_{\mathrm{dir}}$ such that
  \begin{equation*}
    N_f^{(1)}(A, \bar{I}) \ge m.
  \end{equation*}
\end{lemma}
\begin{proof}
  Fix $A$.
  It suffices to show properties (i) and (ii) stated above.
  We first show (i) by induction.
  At the start of iteration $k$ ($k = 1, \ldots, m$), suppose that $k - 1$ objective queries and responses have occurred, fixing the directions $v_{[1]}, \ldots, v_{[k - 1]}$.
  By \cref{lem:objective-consistency}, the preceding history is consistent with $(f_{v^{(k - 1)}}, \delta_{\mathcal{C}})$.
  Thus, $A$ is defined on this history and returns either an objective query or an output.
  Call this point $x$.
  Suppose for contradiction that $x$ is an output.
  Keep $v_{[i]} = v_{[i]}^{(k - 1)}$ for $i = 1, \ldots, k - 1$.
  Use \cref{eq:obj-direction-availability} to choose each remaining $v_{[i]}$ orthogonal to $x_{[i]}^{(1)}, \ldots, x_{[i]}^{(k - 1)}, x_{[i]}$ for $i=k, \ldots, m$.
  Set $v \coloneqq (v_{[1]}, \ldots, v_{[m]}) \in \mathcal{V}^m$.
  For all $j = 1, \ldots, k - 1$, $v$ and $v^{(j)}$ have the same first $j$ blocks, and each remaining block is orthogonal to the corresponding block of $x^{(j)}$.
  Thus, the same argument establishing \cref{eq:objective-fixed-response} gives $y^{(j)} = (f_v(x^{(j)}), \nabla f_v(x^{(j)}))$ for all $j = 1, \ldots, k - 1$.
  As in the proof of \cref{lem:projection-rotation}, this implies that $A$ also outputs $x$ on $(f_v, \delta_{\mathcal{C}})$, and $x$ must be $\varepsilon$-stationary.
  By construction, $v_{[m]}^\top x_{[m]} = 0$.
  Thus, $\varepsilon \ge \dist(0, \nabla f_v(x) + N_{\mathcal{C}}(x)) > \frac{1}{32 \sqrt{2 m}} \ge \varepsilon$ by \cref{eq:constrained-stationary,eq:obj-residual-assumption} and the accuracy assumption, which is a contradiction.
  Therefore, $x$ is the objective query.
  The direction choices and objective response are well defined as explained above, completing the induction.

  We next show (ii).
  Let $\bar{I}$ be the instance defined in \cref{line:objective-final-instance}.
  By \cref{lem:objective-consistency}, the constructed $m$ pairs are the first $m$ objective query-response pairs of $A$ on $\bar{I}$.
  Hence, $N_f^{(1)}(A, \bar{I}) \ge m$, completing the proof.
\end{proof}

\subsection{Construction of the direction set}
\label{sec:obj-construction}

The remaining task to prove the lower bound is to construct the direction set $\mathcal{V}$ satisfying \cref{eq:obj-direction-availability,eq:obj-residual-assumption}.
In this subsection, we construct $\mathcal{V}$.
Let $e_1, \ldots, e_{16m}$ be the standard basis vectors of $\mathbb{R}^{16m}$.
Define $\mathcal{V}$, illustrated in \cref{fig:objective-sets}(b), by
\begin{equation}
  \mathcal{V} \coloneqq \left\{v \in \mathbb{R}^{16m} \;\middle|\;
    \norm{v} \le 1, \;
    \min_{1 \le j \le 16m} \norm{v - e_j} \le \frac{1}{4}
  \right\}.
  \label{eq:obj-directions}
\end{equation}
We first verify the initial gap and Lipschitz conditions for the objective functions.
\begin{lemma}
\label{lem:obj-embedding}
  For every $v \in \mathcal{V}^m$, the objective $f_v$ and the feasible set $\mathcal{C}$ satisfy
  \begin{equation*}
    f_v(x^{(0)}) - \inf_{x \in \mathcal{C}} f_v(x) \le 1,
    \qquad \Lip(\nabla f_v) \le 1,
    \qquad \Lip(\nabla^i f_v) = 0 \qquad\text{for all } i \ge 2.
  \end{equation*}
\end{lemma}
\begin{proof}
  For $i=1,\dots,m$, $v \in \mathcal{V}^m$ implies $\norm{v_{[i]}} \le 1$ by the definition in \cref{eq:obj-directions}, and $x \in \mathcal{C}$ implies $\norm{x_{[i]}} \le \norm{x_{[i]}}_1 \le \sqrt{2/m}$ by the definition in \cref{eq:obj-product-simplex}.
  Thus,
  \begin{equation*}
    \abs{v_{[i]}^\top x_{[i]}}
    \le \norm{v_{[i]}} \norm{x_{[i]}}
    \le \sqrt{2/m}.
  \end{equation*}
  Since $f_v(x^{(0)}) = f_v(0_n) = 0$, the definition of $f_v$ in \cref{eq:obj-unknown-quadratic} and this bound give
  \begin{equation*}
    f_v(x^{(0)}) - f_v(x)
     = \frac{v_{[1]}^\top x_{[1]}}{\sqrt{2 m}}
      + \frac{1}{2} \sum_{i = 2}^m
      (v_{[i - 1]}^\top x_{[i - 1]}) (v_{[i]}^\top x_{[i]})
     \le \frac{\sqrt{2/m}}{\sqrt{2 m}}
    + \frac{1}{2} (m - 1) \frac{2}{m}
    = 1.
  \end{equation*}
  Taking the supremum over $x \in \mathcal{C}$ proves the initial gap bound.

  For every $x \in \mathbb{R}^n$, differentiating $f_v$ in \cref{eq:obj-unknown-quadratic} twice gives the Hessian blocks
  \begin{equation*}
    [\nabla^2 f_v(x)]_{[i],[j]}
    = \begin{cases}
      -\frac{1}{2} v_{[i]} v_{[j]}^\top & \abs{i - j} = 1, \\
      0_{16m \times 16m} & \text{otherwise}
    \end{cases}
    \qquad\text{for all } i,j=1,\dots,m.
  \end{equation*}
  Since $\nabla^2 f_v(x)$ is symmetric, each pair of adjacent blocks contributes twice to the quadratic form, canceling the factor $\frac{1}{2}$.
  Thus, for every $u \in \mathbb{R}^n$, we have
  \begin{align*}
    &\abs{u^\top \nabla^2 f_v(x) u}
    = \abs{\sum_{i = 1}^{m - 1}
    u_{[i]}^\top (v_{[i]} v_{[i + 1]}^\top) u_{[i + 1]}}
    = \abs{\sum_{i = 1}^{m-1} (v_{[i]}^\top u_{[i]}) (v_{[i + 1]}^\top u_{[i + 1]})}\\
    \le{}& \frac{1}{2} \sum_{i = 1}^{m - 1}
      \qty((v_{[i]}^\top u_{[i]})^2 + (v_{[i + 1]}^\top u_{[i + 1]})^2)
      \le \sum_{i = 1}^{m} \norm{u_{[i]}}^2 = \norm{u}^2,
  \end{align*}
  where we used $\abs{\alpha \beta} \le \frac{1}{2}(\alpha^2 + \beta^2)$ and $\norm{v_{[i]}} \le 1$.
  This gives $\norm{\nabla^2 f_v(x)} \le 1$, proving $\Lip(\nabla f_v) \le 1$.
  Since $f_v$ is at most quadratic, $\Lip(\nabla^i f_v) = 0$ for $i \ge 2$.
\end{proof}

\subsection{Direction selection and stationarity bounds}
\label{sec:obj-information}

Next, we verify that the direction set $\mathcal{V}$ and objective functions $f_v$ satisfy the conditions \cref{eq:obj-direction-availability,eq:obj-residual-assumption}.

\begin{lemma}
\label{lem:obj-direction-availability}
  The set $\mathcal{V}$ satisfies \cref{eq:obj-direction-availability}, that is, for all $k=0, \ldots, m-1$, $i=k+1, \ldots, m$, and $x^{(1)}, \ldots, x^{(k)}, x \in \mathbb{R}^n$,
  \begin{equation*}
    \exists v_{[i]} \in \mathcal{V} \text{ such that }
    v_{[i]}^\top x_{[i]}^{(1)} = \cdots = v_{[i]}^\top x_{[i]}^{(k)}
    = v_{[i]}^\top x_{[i]} = 0.
  \end{equation*}
\end{lemma}
\begin{proof}
  Fix $k$, $i$, and the points.
  Define $S \coloneqq \operatorname{span}\{x_{[i]}^{(1)}, \ldots, x_{[i]}^{(k)}, x_{[i]}\} \subseteq \mathbb{R}^{16m}$
  and let $u_1, \ldots, u_d \in \mathbb{R}^{16m}$ be an orthonormal basis of $S$,
  where $d \coloneqq \dim S \le k + 1$.
  Let $S^\perp$ be the orthogonal complement of $S$.
  Since the distance from a vector to $S^\perp$ is the norm of its projection onto $(S^\perp)^\perp = S$, we have
  \begin{equation*}
    \sum_{j = 1}^{16m} \dist(e_j, S^\perp)^2
    = \sum_{j = 1}^{16m} \sum_{\ell = 1}^{d} \abs{e_j^\top u_\ell}^2
    = \sum_{\ell = 1}^{d} \sum_{j = 1}^{16m} \abs{e_j^\top u_\ell}^2
    = \sum_{\ell = 1}^{d} \norm{u_\ell}^2
    = d \le k + 1.
  \end{equation*}
  Choosing $e_j \in \mathbb{R}^{16m}$ with the smallest distance to $S^\perp$, we obtain $\dist(e_j, S^\perp)^2 \le \frac{k + 1}{16 m}$.
  Let $v_{[i]}$ be the orthogonal projection of $e_j$ onto $S^\perp$.
  Since $v_{[i]} \in S^\perp$, we have $v_{[i]}^\top x_{[i]}^{(1)} = \cdots = v_{[i]}^\top x_{[i]}^{(k)} = v_{[i]}^\top x_{[i]} = 0$, as required.
  We also have
  \begin{equation*}
    \norm{v_{[i]}} \le \norm{e_j} = 1,
    \qquad
    \norm{v_{[i]} - e_j}
    = \dist(e_j, S^\perp)
    \le \sqrt{\frac{k + 1}{16m}}
    \le \sqrt{\frac{m}{16 m}}
    = \frac{1}{4},
  \end{equation*}
  which means $v_{[i]} \in \mathcal{V}$ by the definition in \cref{eq:obj-directions}, completing the proof.
\end{proof}

\begin{lemma}
\label{lem:obj-residual}
  The objective functions $f_v$ satisfy \cref{eq:obj-residual-assumption}, that is, for all $v \in \mathcal{V}^m$ and $x \in \mathbb{R}^n$ with $v_{[m]}^\top x_{[m]} = 0$,
  \begin{equation*}
    \dist(0, \nabla f_v(x) + N_{\mathcal{C}}(x)) > \frac{1}{32 \sqrt{2 m}}.
  \end{equation*}
\end{lemma}
\begin{proof}
  Fix $v$ and $x$ as in the statement.
  Since $\dist(0, \nabla f_v(x) + N_{\mathcal{C}}(x))$ is infinite outside $\mathcal{C}$, we assume $x \in \mathcal{C}$.
  By the definition of $\mathcal{C}$ in \cref{eq:obj-product-simplex}, we have
  \begin{equation}
    x_{[i]} \in \mathbb{R}^{16m}_+, \qquad \norm{x_{[i]}} \le \norm{x_{[i]}}_1 \leq \sqrt{2/m} \qquad\text{for all } i = 1, \ldots, m.
    \label{eq:obj-block-bounds}
  \end{equation}
  For each $i = 1, \ldots, m$, choose $e_j$ such that $\norm{v_{[i]} - e_j} \le \frac{1}{4}$, as guaranteed by the definition of $\mathcal{V}$ in \cref{eq:obj-directions}.
  Now, we set $d_{[i]} \coloneqq (e_j - x_{[i]}/\sqrt{2/m})/2 \in \mathbb{R}^{16m}$.
  By \cref{eq:obj-block-bounds}, $\norm{d_{[i]}} \le (1 + \norm{x_{[i]}}/\sqrt{2/m})/2 \le 1$.
  Since $\sqrt{2/m} e_j$ belongs to the $i$th factor of $\mathcal{C}$, for every $w \in N_{\mathcal{C}}(x)$, the definition of the normal cone in \cref{eq:normal-cone-definition} yields
  \begin{equation*}
    (2\sqrt{2/m}) w_{[i]}^\top d_{[i]} = w_{[i]}^\top(\sqrt{2/m} e_j - x_{[i]}) \le 0.
  \end{equation*}
  Then, the Cauchy--Schwarz inequality, $\norm{d_{[i]}} \le 1$, and $w_{[i]}^\top d_{[i]} \le 0$ give
  \begin{align}
    \dist(0, \nabla f_v(x) + N_{\mathcal{C}}(x))
    &= \inf_{w \in N_{\mathcal{C}}(x)} \norm{\nabla f_v(x) + w} \ge \inf_{w \in N_{\mathcal{C}}(x)} -\qty([\nabla f_v(x)]_{[i]} + w_{[i]})^\top d_{[i]} \notag \\
    &\ge -[\nabla f_v(x)]_{[i]}^\top d_{[i]}.
    \label{eq:obj-block-residual}
  \end{align}

  We now choose $i$ so that the right-hand side of \cref{eq:obj-block-residual} has a positive lower bound.
  Let $i$ be the first index such that $v_{[i]}^\top x_{[i]} \le 1/\sqrt{2 m}$, which exists because $v_{[m]}^\top x_{[m]} = 0$ by assumption.
  By Cauchy--Schwarz and the choice of $i$, we have
  \begin{align}
    v_{[i]}^\top e_j
    &= \qty(1 + (v_{[i]} - e_j)^\top e_j)
    \ge 1 - \norm{v_{[i]} - e_j}
    \ge \frac{3}{4}, \notag \\
    v_{[i]}^\top d_{[i]}
    &= \frac{1}{2} \qty(v_{[i]}^\top e_j - \frac{v_{[i]}^\top x_{[i]}}{\sqrt{2/m}})
    \ge \frac{1}{2} \qty(\frac{3}{4} - \frac{1/\sqrt{2 m}}{\sqrt{2/m}}) = \frac{1}{8}.
    \label{eq:obj-descent-direction}
  \end{align}
  For $i > 1$, the minimality of $i$ gives $v_{[i - 1]}^\top x_{[i - 1]} > 1/\sqrt{2 m}$.
  For $i < m$, choose $j'$ such that $\norm{v_{[i + 1]} - e_{j'}} \le \frac{1}{4}$, as guaranteed by \cref{eq:obj-directions}.
  Using \cref{eq:obj-block-bounds}, we also have
  \begin{equation*}
    v_{[i+1]}^\top x_{[i+1]}
     = e_{j'}^\top x_{[i+1]} + (v_{[i+1]} - e_{j'})^\top x_{[i+1]} \ge -\norm{v_{[i+1]} - e_{j'}} \norm{x_{[i+1]}}
    \ge -\frac{1}{2 \sqrt{2 m}}.
  \end{equation*}
  Thus, differentiating $f_v$ in \cref{eq:obj-unknown-quadratic} and using these bounds and \cref{eq:obj-descent-direction} yields
  \begin{equation*}
    -[\nabla f_v(x)]_{[i]}^\top d_{[i]}
    = \frac{v_{[i-1]}^\top x_{[i - 1]}+v_{[i+1]}^\top x_{[i+1]}}{2} v_{[i]}^\top d_{[i]}
    > \frac{1}{16} \qty(\frac{1}{\sqrt{2 m}} - \frac{1}{2 \sqrt{2 m}})
    \ge \frac{1}{32 \sqrt{2 m}}
  \end{equation*}
  for $i=2,\ldots,m-1$, which gives the desired bound.
  For $i = 1$, the linear term contributes $v_{[1]}^\top d_{[1]}/\sqrt{2 m}$, so the same estimates give $-[\nabla f_v(x)]_{[1]}^\top d_{[1]} \ge \frac{3}{32 \sqrt{2 m}}$.
  For $i = m$, only the left-neighbor term remains, giving $-[\nabla f_v(x)]_{[m]}^\top d_{[m]} > \frac{1}{16 \sqrt{2 m}}$.
  Combining these bounds with \cref{eq:obj-block-residual} proves the claim.
\end{proof}

\subsection{Main results and consequences}
\label{sec:obj-main}

Lastly, we combine the previous lemmas to prove the lower bound on the first-order objective complexity, and then derive some consequences.
Recall that $\mathcal{I}_1(1; 1)$ is the class defined in \cref{eq:problem-class} with initial gap at most $1$ and $\Lip(\nabla f) \le 1$.

\begin{proposition}
\label{prop:objective-lower}
  Using $\mathcal{C}$ in \cref{eq:obj-product-simplex} and $f_v$ constructed above, define
  \begin{equation*}
    \mathcal{I}_{\mathrm{obj}}
    \coloneqq \left\{(f_v, \delta_{\mathcal{C}}) \;\middle|\;
      m \ge 2 \text{ is an integer}, \; v \in \mathcal{V}^m\right\}
    \subseteq \mathcal{I}_1(1; 1).
  \end{equation*}
  There exist $c_1, \varepsilon_1 > 0$ such that for every $0 < \varepsilon \le \varepsilon_1$,
  \begin{equation*}
    \inf_{A \in \mathcal{A}_{\mathcal{C}}^{(1)}(\mathcal{I}_{\mathrm{obj}}, \varepsilon)}
    \sup_{I \in \mathcal{I}_{\mathrm{obj}}} N_f^{(1)}(A, I)
    \ge c_1 \varepsilon^{-2}.
  \end{equation*}
\end{proposition}
\begin{proof}
  Set $\varepsilon_1 = \frac{1}{64}$ and $c_1 = \varepsilon_1^2$.
  By \cref{lem:obj-embedding}, the initial gap is at most $1$ and $\Lip(\nabla f_v) \le 1$.
  Hence $\mathcal{I}_{\mathrm{obj}} \subseteq \mathcal{I}_1(1; 1)$.
  Fix $0 < \varepsilon \le \varepsilon_1$ and $A \in \mathcal{A}_{\mathcal{C}}^{(1)}(\mathcal{I}_{\mathrm{obj}}, \varepsilon)$, and choose $m = 1 + \left\lfloor(\varepsilon_1/\varepsilon)^2\right\rfloor \ge 2$.
  Since $\varepsilon \le \varepsilon_1$, we have $m \le 1 + (\varepsilon_1/\varepsilon)^2 \le 2 (\varepsilon_1/\varepsilon)^2$, and hence the accuracy condition in \cref{lem:obj-information} holds:
  \begin{equation*}
    \frac{1}{32 \sqrt{2 m}}
    = \varepsilon_1 \sqrt{\frac{2}{m}}
    \ge \varepsilon_1 \sqrt{\frac{2}{2 (\varepsilon_1/\varepsilon)^2}}
    = \varepsilon.
    \qquad (\text{definition of $\varepsilon_1$})
  \end{equation*}
  By \cref{lem:obj-direction-availability,lem:obj-residual}, the hypotheses of \cref{lem:obj-information} hold at accuracy $\varepsilon$.
  That lemma therefore yields an instance $I \in \mathcal{I}_{\mathrm{obj}}$ such that $N_f^{(1)}(A, I) \ge m = 1 + \left\lfloor(\varepsilon_1/\varepsilon)^2\right\rfloor \ge c_1 \varepsilon^{-2}$.
  This proves the claimed lower bound.
\end{proof}

Now, we extend this lower bound to more general instances by scaling the objective and feasible set, as in \cref{sec:projection-main}.
\begin{theorem}
\label{thm:first-order-objective}
  Let $c_1$ and $\varepsilon_1$ be as in \cref{prop:objective-lower}.
  Fix an integer $r \ge 1$ and positive $\Delta, L_1, L_r$, and write $\mathcal{I} \coloneqq \mathcal{I}_r(\Delta; L_1, L_r)$.
  For every $0 < \varepsilon \le \varepsilon_1 \sqrt{\Delta L_1}$,
  \begin{equation*}
    c_1 \Delta L_1 \varepsilon^{-2}
    \le \inf_{A \in \mathcal{A}^{(1)}(\mathcal{I}, \varepsilon)}
    \sup_{I \in \mathcal{I}} N_f^{(1)}(A, I).
  \end{equation*}
  The lower bound holds with a quadratic objective function and $g = \delta_{\mathcal{C}}$ for a known feasible polytope $\mathcal{C}$.
\end{theorem}
\begin{proof}
  As in \cref{thm:proximal-complexity}, scaling by $s = \sqrt{\Delta/L_1}$ preserves the objective count and gives instances in $\mathcal{I}$ by \cref{lem:obj-embedding}.
  Since the polytope is known, projections require no objective calls.
  At accuracy $\varepsilon/\sqrt{\Delta L_1} \le \varepsilon_1$, \cref{prop:objective-lower} gives the claimed bound.
\end{proof}

The following result is a consequence of applying the existing unconstrained lower bound~\citep[Theorem~1]{carmonLowerBoundsFinding2020} to our problem class.
\begin{theorem}
\label{thm:higher-order-objective}
  Fix an integer $q \ge 1$ and positive $\Delta, L_1, L_q$, and write $\mathcal{I} \coloneqq \mathcal{I}_q(\Delta; L_1, L_q)$.
  There exist positive constants $c_q$ depending only on $q$ and $\varepsilon_0$ depending only on $q, \Delta, L_1, L_q$ such that, for every $0 < \varepsilon \le \varepsilon_0$,
  \begin{equation*}
    c_q \Delta L_q^{1/q} \varepsilon^{-(q + 1)/q}
    \le \inf_{A \in \mathcal{A}^{(q)}(\mathcal{I}, \varepsilon)}
    \sup_{I \in \mathcal{I}} N_f^{(q)}(A, I).
  \end{equation*}
\end{theorem}
\begin{proof}
  The case $q = 1$ follows from \cref{thm:first-order-objective} with $r = 1$, so assume $q \ge 2$.
  The construction in~\citep[Theorem~1 and section~4.3]{carmonLowerBoundsFinding2020}, with $g = 0$, gives the claimed lower bound except that $\Lip(\nabla f) \le L_1$ is not imposed and the output need not be a queried point in our model.
  Note that the deterministic resisting oracle argument in~\citep[Appendix~A]{carmonLowerBoundsFinding2020} does not require measurability of the query maps.
  By~\citep[Lemma~3(iii) and section~4.3]{carmonLowerBoundsFinding2020}, the scaled instances satisfy $\Lip(\nabla f) \le C_q L_q^{1/q} \varepsilon^{(q - 1)/q}$, where $C_q > 0$ depends only on $q$.
  Taking $\varepsilon_0$ sufficiently small gives $(f, 0) \in \mathcal{I}$, and querying the output adds at most one call, absorbed by reducing $c_q$ and $\varepsilon_0$.
\end{proof}

\section{Simultaneous upper bounds on oracle calls}
\label{sec:upper-bounds}

In this section, we construct algorithms whose oracle complexity simultaneously matches the lower bounds shown in \cref{sec:projection-complexity,sec:objective-complexity} up to constant factors.
While lower bounds for the general composite problem follow from the constrained special case, the converse holds for upper bounds.
Thus, we focus on the general composite problem \cref{prob:problem-composite}.
For $\lambda > 0$ and $x \in \mathbb{R}^n$, define $\operatorname{prox}_{\lambda g}(x)$ as a minimizer of $g(y) + \frac{\norm{y - x}^2}{2 \lambda}$ over $y \in \mathbb{R}^n$.
Since the optimality condition for this convex problem is $0 \in \partial g(y) + \frac{y - x}{\lambda}$, we have
\begin{equation}
  y = \operatorname{prox}_{\lambda g}(x)
  \quad\text{if and only if}\quad
  \frac{x - y}{\lambda} \in \partial g(y).
  \label{eq:prox-optimality}
\end{equation}
We distinguish iterates $z^{(k)}$ from query points $x^{(k)}$, with $z^{(0)} = x^{(0)}$.

\subsection{First-order upper bounds}
\label{sec:first-order-upper}

We first give a short proof of the standard first-order upper bounds~\citep[Theorem~10.15(c)]{doi:10.1137/1.9781611974997}, with explicit constants for our setting.
For a target accuracy $\varepsilon > 0$ and a gradient Lipschitz bound $L_1 > 0$, ProxGD proceeds as follows.
Starting from the initial point $z^{(0)}$, compute $z^{(k + 1)} \coloneqq \operatorname{prox}_{g/L_1}(z^{(k)} - L_1^{-1} \nabla f(z^{(k)}))$ at each iteration $k \ge 0$.
If $2 L_1 \norm{z^{(k)} - z^{(k + 1)}} \le \varepsilon$, output $z^{(k + 1)}$.
Otherwise, continue to the next iteration.
The convergence analysis of this algorithm is given in the next theorem.

\begin{theorem}
\label{thm:first-order-upper}
  Fix positive $\Delta, L_1$.
  For every $I \in \mathcal{I} \coloneqq \mathcal{I}_1(\Delta; L_1)$ and $\varepsilon > 0$, ProxGD with stepsize $1/L_1$ outputs an $\varepsilon$-stationary point with
  \begin{equation*}
    N_f^{(1)} = N_g \le 1 + 8 \Delta L_1 \varepsilon^{-2}.
  \end{equation*}
\end{theorem}
\begin{proof}
  The relation \cref{eq:prox-optimality} gives
  \begin{align*}
    \dist(0, \nabla f(z^{(k + 1)}) + \partial g(z^{(k + 1)}))
    &\le \norm{\nabla f(z^{(k + 1)})
      + L_1 (z^{(k)} - L_1^{-1} \nabla f(z^{(k)}) - z^{(k + 1)})} \\
    &\le 2 L_1 \norm{z^{(k)} - z^{(k + 1)}}, \qquad\quad \text{($L_1$-Lipschitz)}\\
    F(z^{(k)}) - F(z^{(k + 1)})
    &\ge \frac{L_1}{2} \norm{z^{(k)} - z^{(k + 1)}}^2.
    \qquad\quad (\text{by~\citep[Lemma~10.4]{doi:10.1137/1.9781611974997}})
  \end{align*}
  By the first bound, the stopping criterion guarantees $\varepsilon$-stationarity of the output.
  At each nonterminal iteration, $ F(z^{(k)}) - F(z^{(k + 1)}) > \frac{\varepsilon^2}{8 L_1}$ by the second bound.
  Hence the initial gap bounds the total number of iterations, and thus both oracle counts simultaneously, by $1 + 8 \Delta L_1 \varepsilon^{-2}$.
\end{proof}

\subsection{Higher-order upper bounds}
\label{sec:higher-order-upper}

We next show higher-order bounds.
Fix an integer $q \ge 1$ and positive $L_1, L_q$.
Our algorithm uses a single $q$th-order objective oracle call at any center $a \in \mathbb{R}^n$ to construct the Taylor polynomial $p_a \colon \mathbb{R}^n \to \mathbb{R}$:
\begin{equation*}
  p_a(z) \coloneqq f(a)
  + \sum_{i = 1}^q \frac{\nabla^i f(a)[z - a, \ldots, z - a]}{i!}.
\end{equation*}
For $\varepsilon > 0$, the Taylor remainder bound~\citep[Lemma~2.1]{cartisSharpWorstCaseEvaluation2020} gives
\begin{equation}
  \norm{\nabla p_a(z) - \nabla f(z)}
  \le \frac{L_q}{q!} \norm{z - a}^q
  \le \frac{\varepsilon}{4}
  \qquad\text{when } \norm{z - a} \le R \coloneqq \left(\frac{q! \varepsilon}{4 L_q}\right)^{1/q}.
  \label{eq:upper-model-bounds}
\end{equation}
Using this model, consider the iteration in \cref{alg:higher-order-upper}.
\begin{algorithm}[tbp]
  \caption{Proximal steps with Taylor polynomial updates}
  \label{alg:higher-order-upper}
  {
  \begin{algorithmic}[1]
    \STATE $a \gets z^{(0)}$ and compute $p_a(z)$.
    \FOR{$k = 0, 1, \ldots$}
      \STATE $z^{(k + 1)} \gets \operatorname{prox}_{g/(2 L_1)}(z^{(k)} - \frac{1}{2 L_1} \nabla p_a(z^{(k)}))$.
      \STATE \algorithmicif\ $\norm{z^{(k + 1)} - z^{(k)}} \le \frac{\varepsilon}{4 L_1}$ \algorithmicthen\ \algorithmicreturn\ $z^{(k + 1)}$.
      \STATE \algorithmicif\ $\norm{z^{(k + 1)} - a} > R$ \algorithmicthen\ $a \gets z^{(k + 1)}$ and update $p_a(z)$.
    \ENDFOR
  \end{algorithmic}
  }
\end{algorithm}
The center update ensures $\norm{z^{(k)} - a} \le R$ holds before each proximal step.
We bound the proximal step count for the model computations, excluded from the evaluation bounds in~\citep{cartisAdaptiveCubicRegularization2012,cartisSharpWorstCaseEvaluation2020}.

\begin{theorem}
\label{thm:higher-order-upper}
  Fix an integer $q \ge 1$ and positive $\Delta, L_1, L_q$.
  For every $I \in \mathcal{I} \coloneqq \mathcal{I}_q(\Delta; L_1, L_q)$ and $\varepsilon > 0$, \cref{alg:higher-order-upper} outputs an $\varepsilon$-stationary point with
  \begin{equation*}
      N_f^{(q)}
      \le 1 + 8 \Delta \qty(\frac{4 L_q}{q!})^{1/q}
      \varepsilon^{-(q + 1)/q}, \qquad
      N_g
      \le 1 + 32 \Delta L_1 \varepsilon^{-2}.
  \end{equation*}
\end{theorem}
\begin{proof}
Define $\mathcal{K}$ as the set of indices of all nonterminal iterations.
Applying \cref{eq:prox-optimality} with $\lambda = \frac{1}{2 L_1}$ gives
\begin{equation*}
  -\nabla p_a(z^{(k)}) - 2 L_1 (z^{(k + 1)} - z^{(k)})
  = \frac{z^{(k)} - \lambda \nabla p_a(z^{(k)}) - z^{(k + 1)}}{\lambda}
  \in \partial g(z^{(k + 1)}).
\end{equation*}
Thus, at a terminal iteration, the output point satisfies
\begin{align*}
  &\dist(0, \nabla f(z^{(k + 1)}) + \partial g(z^{(k + 1)})) \\
  \le{}& \norm{\nabla f(z^{(k + 1)}) - \nabla p_a(z^{(k)}) - 2 L_1 (z^{(k + 1)} - z^{(k)})} \\
  \le{}& \norm{\nabla f(z^{(k + 1)}) - \nabla f(z^{(k)})} + \norm{\nabla f(z^{(k)}) - \nabla p_a(z^{(k)})} + 2 L_1 \norm{z^{(k + 1)} - z^{(k)}} \\
  \le{}& 3 L_1 \norm{z^{(k + 1)} - z^{(k)}} + \frac{\varepsilon}{4}
  \le \frac{3 \varepsilon}{4} + \frac{\varepsilon}{4} = \varepsilon.
  \quad (\text{$L_1$-Lipschitz, \cref{eq:upper-model-bounds}, stopping criterion})
\end{align*}
Fix a nonterminal iteration $k \in \mathcal{K}$.
The descent lemma and the proximal inequality applied to $\frac{g}{2 L_1}$ with $z^{(k)}$~\citep[Lemma~5.7 and Theorem~6.39(iii)]{doi:10.1137/1.9781611974997} give
\begin{align*}
  f(z^{(k)}) - f(z^{(k + 1)})
  &\ge -\langle \nabla f(z^{(k)}), z^{(k + 1)} - z^{(k)} \rangle
  - \frac{L_1}{2} \norm{z^{(k + 1)} - z^{(k)}}^2, \\
  g(z^{(k)}) - g(z^{(k + 1)})
  &\ge \langle \nabla p_a(z^{(k)}), z^{(k + 1)} - z^{(k)} \rangle
  + 2 L_1 \norm{z^{(k + 1)} - z^{(k)}}^2.
\end{align*}
Adding these inequalities and using $F = f + g$, we obtain
\begin{flalign*}
  &F(z^{(k)}) - F(z^{(k + 1)}) \\
  \ge{}& \frac{3 L_1}{2} \norm{z^{(k + 1)} - z^{(k)}}^2
  + \langle \nabla p_a(z^{(k)}) - \nabla f(z^{(k)}), z^{(k + 1)} - z^{(k)} \rangle \\
  \ge{}& \frac{3 L_1}{2} \norm{z^{(k + 1)} - z^{(k)}}^2
  - \norm{\nabla p_a(z^{(k)}) - \nabla f(z^{(k)})} \norm{z^{(k + 1)} - z^{(k)}}
  & \mathllap{\text{(Cauchy--Schwarz)}} & \\
  >{}&
  \frac{3 L_1}{2} \frac{\varepsilon}{4 L_1} \norm{z^{(k + 1)} - z^{(k)}} - \frac{\varepsilon}{4} \norm{z^{(k + 1)} - z^{(k)}}
  & \mathllap{\text{(nonterminal step, \cref{eq:upper-model-bounds})}} & \\
  ={}& \frac{\varepsilon}{8} \norm{z^{(k + 1)} - z^{(k)}}.
\end{flalign*}
Summing over $\mathcal{K}$, telescoping, and passing to the limit gives
\begin{equation}
  \sum_{k \in \mathcal{K}} \norm{z^{(k + 1)} - z^{(k)}}
  \le \frac{8}{\varepsilon} \left(F(z^{(0)}) - \inf_{z \in \mathbb{R}^n} F(z)\right)
  \le \frac{8 \Delta}{\varepsilon}.
  \label{eq:upper-total-length}
\end{equation}
Since each summand is greater than $\frac{\varepsilon}{4 L_1}$, \cref{eq:upper-total-length} implies that $\abs{\mathcal{K}} \le 32 \Delta L_1 \varepsilon^{-2}$.
Thus, $N_g = \abs{\mathcal{K}} + 1 \le 1 + 32 \Delta L_1 \varepsilon^{-2}$, including the proximal oracle call at the terminal iteration.
Let $J$ be the number of center updates and $t_1 < \cdots < t_J$ their iterate indices, with $t_0 = 0$.
Including the initial objective query, $N_f^{(q)} = J + 1$.
The step index sets $\{t_{j - 1}, \ldots, t_j - 1\}$ are pairwise disjoint subsets of $\mathcal{K}$.
Thus, by the center update condition, the triangle inequality, and \cref{eq:upper-total-length}, we have
\begin{equation*}
  (N_f^{(q)} - 1) R
   = J R
  \le \sum_{j = 1}^{J} \norm{z^{(t_j)} - z^{(t_{j - 1})}} \le \sum_{k \in \mathcal{K}} \norm{z^{(k + 1)} - z^{(k)}}
  \le \frac{8 \Delta}{\varepsilon},
\end{equation*}
which gives $N_f^{(q)} \le 1 + \frac{8 \Delta}{\varepsilon R} = 1 + 8 \Delta \left(\frac{4 L_q}{q!}\right)^{1/q} \varepsilon^{-(q + 1)/q}$.
\end{proof}

Lastly, we summarize the results stated in \cref{tab:main-exponents} in \cref{sec:intro}.
For each fixed integer $j \ge 1$ and fixed positive $\Delta, L_1, L_j$, abbreviate $\mathcal{I}_j(\Delta; L_1, L_j)$ as $\mathcal{I}_j$.
By \cref{thm:first-order-objective,thm:proximal-complexity,thm:first-order-upper}, the following bounds hold for any fixed integer $r \ge 1$ and are attained simultaneously by ProxGD:
\begin{equation*}
  \inf_{A \in \mathcal{A}^{(1)}(\mathcal{I}_{r}, \varepsilon)}
  \sup_{I \in \mathcal{I}_{r}} N_f^{(1)}(A, I)
  = \Theta(\varepsilon^{-2}), \quad
  \inf_{A \in \mathcal{A}^{(1)}(\mathcal{I}_{r}, \varepsilon)}
  \sup_{I \in \mathcal{I}_{r}} N_g(A, I)
  = \Theta(\varepsilon^{-2}).
\end{equation*}
By \cref{thm:proximal-complexity,thm:higher-order-objective,thm:higher-order-upper}, the following are also attained simultaneously:
\begin{equation*}
  \inf_{A \in \mathcal{A}^{(q)}(\mathcal{I}_q, \varepsilon)}
  \sup_{I \in \mathcal{I}_q} N_f^{(q)}(A, I)
  = \Theta(\varepsilon^{-(q + 1)/q}), \quad
  \inf_{A \in \mathcal{A}^{(q)}(\mathcal{I}_q, \varepsilon)}
  \sup_{I \in \mathcal{I}_q} N_g(A, I)
  = \Theta(\varepsilon^{-2}).
\end{equation*}
Together with \cref{cor:unbounded-proximal}, the complexity claims stated in \cref{sec:intro} are established.

Although the lower bounds above are proved separately, for each successful deterministic algorithm and sufficiently small $\varepsilon>0$, both bounds hold on a single instance.
\begin{remark}
\label{rem:simultaneous-lower}
  Take the scaled constructions $(f_{\mathrm{proj}},\mathcal{C}_{\mathrm{proj}})$ and $(f_{\mathrm{obj}},\mathcal{C}_{\mathrm{obj}})$ from \cref{sec:projection-complexity,sec:objective-complexity}, each with initial gap at most $\Delta/2$.
  Define $f(x_p, x_o) \coloneqq f_{\mathrm{proj}}(x_p) + f_{\mathrm{obj}}(x_o)$ with the constraint $(x_p, x_o) \in \mathcal{C} \coloneqq \mathcal{C}_{\mathrm{proj}} \times \mathcal{C}_{\mathrm{obj}}$.
  Apply \cref{alg:resisting-oracle,alg:objective-resisting-oracle} to the respective blocks, using each returned $\bar{I}$ for subsequent responses.
  Since $f_{\mathrm{proj}}$ and $\mathcal{C}_{\mathrm{obj}}$ are fixed, neither construction affects the other oracle's responses.
  All responses are consistent with a single fixed product instance, so the algorithm must terminate.
  Since $\varepsilon$-stationarity of the product implies $\varepsilon$-stationarity of each block, both lower bounds hold simultaneously by \cref{lem:projection-rotation,lem:obj-information}.
  For $q \ge 2$, we can use the resisting oracle underlying \cref{thm:higher-order-objective} for the objective block.
\end{remark}

\section{Conclusion}
\label{sec:conclusion}

For deterministic first-order algorithms, we established matching $\Theta(\varepsilon^{-2})$ objective and proximal oracle bounds despite higher-order smoothness of $f$.
With $q$th-order objective information, the objective oracle complexity improves to $\Theta(\varepsilon^{-(q + 1)/q})$ for $q \ge 2$, while the optimal total oracle complexity remains $\Theta(\varepsilon^{-2})$.

We envision several directions for future work.
For fixed integers $r > q \ge 2$, our results leave open the optimal objective oracle complexity on $\mathcal{I}_r$.
The construction used in \cref{thm:higher-order-objective} does not directly yield a matching lower bound on $\mathcal{I}_r$.
Another direction is to extend the lower bounds to randomized algorithms.
For unconstrained problems, some lower bounds have been extended to randomized algorithms~\citep[Theorem~3.1]{zhangMatchingLowerBounds2026}, \citep[Theorem~6.1 and Corollary~6.3]{zhouFindingStationaryPoints2026}.
Studying how alternative oracles for the feasible set affect the optimal complexity would also be a promising direction.

\section*{Disclosure on AI Use}

The authors used ChatGPT to explore ideas, develop proof strategies, and edit the text.
They developed and verified the arguments and revised the exposition throughout.
The authors assume responsibility for all content.

\ifdefined\arxivversion
  \section*{Acknowledgments}
  \paperfunding
\fi

\begingroup
\interlinepenalty=10000
\bibliography{complexity}
\endgroup
\end{document}